\documentclass[11pt,a4paper]{article}
\usepackage[T1]{fontenc}
\usepackage[utf8]{inputenc}
\usepackage{lmodern}
\usepackage{microtype}
\usepackage[margin=29mm]{geometry}
\usepackage{amsmath,amssymb,amsthm,mathtools}
\usepackage{mathrsfs,booktabs,array,longtable,enumitem}
\usepackage{xcolor,graphicx,listings}
\usepackage[titles]{tocloft}
\usepackage[colorlinks=true,linkcolor=blue!45!black,citecolor=blue!45!black,urlcolor=blue!50!black]{hyperref}
\hypersetup{pdftitle={On the geometry of K-semistable manifolds},
 pdfauthor={Gang Tian and Kewei Zhang}}
\numberwithin{equation}{section}
\newtheorem{theorem}{Theorem}[section]
\newtheorem{proposition}[theorem]{Proposition}
\newtheorem{lemma}[theorem]{Lemma}
\newtheorem{corollary}[theorem]{Corollary}
\theoremstyle{definition}
\newtheorem{definition}[theorem]{Definition}
\newtheorem{question}[theorem]{Question}

\theoremstyle{remark}

\newcommand{\R}{\mathbb R}
\newcommand{\Q}{\mathbb Q}
\newcommand{\C}{\mathbb C}
\newcommand{\Pj}{\mathbb P}
\newcommand{\NA}{\mathrm{NA}}

\DeclareMathOperator{\Aut}{Aut}
\DeclareMathOperator{\Fut}{Fut}
\DeclareMathOperator{\Ric}{Ric}
\DeclareMathOperator{\Ent}{Ent}

\DeclareMathOperator{\Bl}{Bl}
\setlist[enumerate]{leftmargin=*,itemsep=3pt,topsep=5pt}
\setlist[itemize]{leftmargin=*,itemsep=3pt,topsep=5pt}
\allowdisplaybreaks[2]
\title{On the geometry of $K$-semistable manifolds}

\author{Gang Tian and Kewei Zhang}
\date{}

\makeatletter
\renewcommand{\@maketitle}{%
  \begin{center}
    {\LARGE\@title\par}
    \ifx\@author\@empty\else
      \vspace{1em}{\large\begin{tabular}[t]{c}\@author\end{tabular}\par}
    \fi
    \ifx\@date\@empty\else\vspace{0.5em}{\large\@date\par}\fi
  \end{center}}
\makeatother
\begin{document}

\maketitle

\begin{abstract}
The geometry of K-semistable objects plays a decisive role in constructing the moduli space of canonical metrics for algebraic manifolds. In the Fano setting, the picture is now almost complete: any K-semistable Fano manifold admits an optimal degeneration into a K-polystable $\mathbb Q$-Fano variety that admits a K\"ahler--Einstein metric. 

However, much less is known for a general polarized K-semistable manifold. In this largely expository paper, we will investigate some bizarre phenomena for K-semistable objects that cannot show up in the Fano setting and propose some open problems for future research.

For instance, we show that the recent example proposed by J. Liu is a K-semistable manifold whose optimal degeneration is an irrationally polarized non-irreducible variety that admits a cscK metric with Poincar\'e type singularities along some divisor. This suggests that one should take irrational polarizations into account when considering test configurations in the cscK problem.

Another interesting phenomenon lies in the behavior of Mabuchi's K-energy. For any K-semistable Fano manifold, C. Li proved that its K-energy must be bounded from below. Unfortunately, this fails in general. We present a K-semistable toric surface whose K-energy does not have a lower bound. This implies that the optimal destabilizing geodesic ray for the K-energy is not always induced from a test configuration.

Finally, we present a common feature that is shared by all K-semistable manifolds. For a reductive group $G$ acting on $(X,L)$, we show that the notion of $G$-equivariant K-semistability is equivalent to K-semistability, extending the Fano results of Datar--Székelyhidi and Z. Zhuang.
\end{abstract}

\setcounter{tocdepth}{1}

\begingroup
\small
\setlength{\cftbeforesecskip}{0.4em}
\tableofcontents
\endgroup

\section{Introduction}

What geometry can one recover from $K$-semistability when a polarized manifold has no constant scalar curvature Kähler (cscK) metric? For a Fano manifold with its anticanonical polarization, the first author proved the equivalence between $K$-polystability and the existence of a Kähler--Einstein (KE) metric \cite{Tian15}. Under the weaker K-semistable assumption, even though KE metrics may not exist, one can still produce a geometrically canonical model. Indeed, one can choose almost Kähler--Einstein metrics with uniformly bounded diameter that converge in the Gromov--Hausdorff sense to a weak Kähler--Einstein metric on some $\Q$-Fano variety. The continuity method and the Kähler--Ricci flow provide two constructions of this limit \cite{TW15,DS16YTD,LiFano,CSW,HanLi}.

The above picture also has a purely algebraic explanation: a $K$-semistable $\Q$-Fano variety admits a special degeneration to a $K$-polystable $\Q$-Fano variety, unique up to isomorphism. See Li--Wang--Xu \cite[Theorem~1.3]{LWX} and also Blum--Xu \cite{BlumXu}. On a smooth Fano manifold, Chi Li further showed that $K$-semistability is equivalent to boundedness below of the Ding functional, and also to boundedness below of the Mabuchi functional in $c_1(-K_X)$ \cite[Theorem~3]{LiFano}.

For an arbitrary polarization, much less is known. This will hence be the main topic of this largely expository article, whose purpose is to propose some novel pictures and open problems for future research.

We begin by noting a deep characterization of K-semistability. Write $K$ for the Mabuchi $K$-energy. Then $K$-semistability is actually equivalent to the inequality
\begin{equation}
    \label{eq:rad-K-geq0}
     K\{u_t\}:=\lim_{t\to\infty}\frac{K(u_t)}{t}\geq0
\end{equation}
for every finite-energy geodesic ray $u$ starting at a fixed smooth potential. This condition is usually called \emph{geodesic semistability} in the literature, which controls the linear growth of $K$ along a ray. This slope criterion for K-semistability has roots in a series of recent works on the uniform Yau--Tian--Donaldson (YTD) correspondence that we briefly list. Chen--Cheng related cscK existence to coercivity of $K$, and Li related the slopes of $K$ to non-Archimedean energies \cite{ChenCheng,Li2022}. Boucksom--Jonsson proved the slope formula of radial K-energy on maximal rays \cite{BoucksomJonsson2025} and obtained a uniform YTD correspondence in terms of $\hat K$-stability. Darvas--Zhang used quantized $K$-energies to give an alternative uniform YTD correspondence in terms of $K^\beta$-stability \cite{DarvasZhang2025}. To prove the uniform YTD conjecture using usual $K$-stability, an approximation step, known as the Boucksom--Jonsson conjecture \cite{Li21,BJ1,BJ2}, is particularly important. It has been recently resolved by Trusiani through special Fujita approximation \cite{Trusiani2026}. This eventually allows one to pass from algebraic tests to all finite-energy rays, as we explain in Section \ref{subsec:trusiani}.

For a ray of zero slope, however, \eqref{eq:rad-K-geq0} leaves open how far $K$ can decrease along the ray and what metric degeneration the ray describes.

With these problems in mind, we first examine J. Liu's proposed counterexample to the classical YTD conjecture \cite{Liu26}, which is a projective bundle over a product of four curves (cf. also \cite{ACGTF}). Liu asserts that this polarized fivefold is $K$-polystable for rational test configurations, which, as far as we are aware of, still needs further verifications from human experts. Our analysis starts from his numerical data and is independent of that assertion. We will explicitly construct smooth metrics in the given integral class whose scalar curvature converges uniformly to a constant. We also confirm that the $K$-energy is bounded from below, which verifies that Liu's fivefold is indeed $K$-semistable.

\begin{figure}\label{fig:cusp}
    \centering
    \includegraphics[width=1\linewidth]{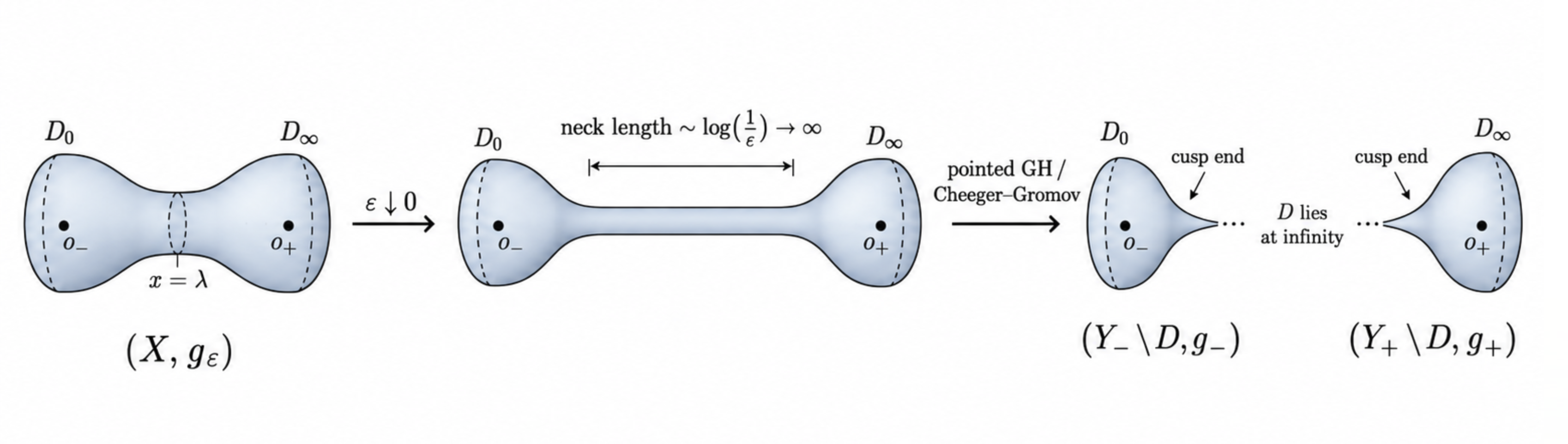}
\caption{Optimal degeneration of Liu's fivefold}
    \label{fig:placeholder}
\end{figure}

Moreover, standard Calabi ansatz calculations show that the momentum profile for the cscK equation on this fivefold has a double zero at $\lambda=(3-\sqrt5)/2$, meaning that non-degenerate ODE solution for the cscK metric does not exist but can be approximated by a sequence of almost cscK solutions. The distance between the two distinguished sections tends to infinity along this sequence. A base point on either side of $\lambda$ gives a complete finite-volume cscK limit with a cusp along some common divisor at infinity (see Figure \ref{fig:cusp}; similar phenomena were also observed in e.g. \cite{Sz09,Li12,Sun19}). This can also be seen on the algebraic side. We apply the standard deformation-to-the-normal-cone construction to the product $X\times\mathbb P^1$ and consider a natural family of polarizations $\mathcal L_c$ on the total space $\mathcal X$ (parametrized by $c\in(0,1)$). The central fiber then becomes two copies of $X$ and the generalized Futaki invariant of the resulting family of test configurations $(\mathcal X,\mathcal L_c)$ vanishes precisely at the irrational value $c=\lambda$. The restrictions of this real polarization to the two components of the central fiber are exactly the classes of the two cusp metrics. Thus the algebraic central fibre records both pointed limits even though the smooth metrics have unbounded diameter. The associated geodesic ray also gives a direct obstruction to cscK existence. Thus the real polarization detects an obstruction that every rational parameter in this family misses! This actually suggests that Liu's fivefold is actually \emph{not} a counterexample to YTD, if we allow irrationally polarized test configurations when defining stability notions (see Question \ref{q:real-YTD}). We refer to Section \ref{sec:liu} for detailed calculations.

Another intriguing point about Liu's example lies in its automorphism group, which is clearly non-discrete. Since the appearance of \cite{Liu26}, we have been curious about the possibility of constructing a similar counterexample with discrete automorphism group, i.e., find a K-stable manifold without cscK metric. This problem was also put forward by the second author in the open problem session of his lectures at ICTP in August 2026. A few weeks later, using AI's help we did obtain a candidate. It is a fivefold arising as a finite quotient of some projective bundle. AI claimed that it is K-stable but not uniformly K-stable (so no cscK), whose proof seems to be even more involved than the one proposed in \cite{Liu26}. Hence we have not yet been able to fully verify it (for this reason we do not present the candidate here). This does suggest an urgent problem: find some computable criterion for K-(poly)stability, at least to the extent that one can handle these explicit examples more easily.

Next we move on to the second example investigated in this paper. Here we are concerned with the behavior of K-energy along optimal degenerations. We construct a K-semistable toric surface $(Y,A)$ such that
\begin{equation}\label{eq:intro-log-bound}
 K(v)\geq-2\log\bigl(1+J(v)\bigr)-C
 \text{ for all }v\in\mathcal E^1(Y,c_1(A)),
\end{equation}
yet on an explicit smooth geodesic ray one has
\begin{equation}\label{eq:intro-log-ray}
 K(v_t)=-c\log t+o(\log t),\qquad c>0.
\end{equation}
Along this ray $J(v_t)$ grows linearly. The estimate \eqref{eq:intro-log-bound} implies \eqref{eq:rad-K-geq0}, so that the surface is indeed $K$-semistable, while the ray shows that logarithmic decrease actually occurs. The reason is already visible in the toric formula for $K$-energy:
\begin{equation}
    \label{eq:toric-K-energy}
    K(\varphi)=\frac1{|P|}\left(-\int_P\log\det D^2u\,dx+\mathcal L_P(u)\right),
\end{equation}
where $P$ denotes the associated moment polytope. Our toric example is delicately constructed so that its linear term $\mathcal L_P$ is nonnegative on all convex functions but it can vanish on some smooth non-affine function $f$. Along the ray induced by $f$, the logarithm of the Hessian determinant in \eqref{eq:toric-K-energy} accounts for the nontrivial decrease in \eqref{eq:intro-log-ray}. In particular this zero-slope ray lies outside the rational piecewise affine directions defining toric test configurations, implying that the optimal destabilizing ray is not necessarily algebraic. But we still expect that the geometry of this ray is not far from being algebraic (e.g. we expect that the limiting object is polarized by some real ample class, possibly with cscK metrics of Poincar\'e type singularities, as in Liu's example). We refer to Section \ref{sec:toric} for the detailed construction. The supplementary numerical data for this toric example is included in the Appendix.

We will also discuss how a group action can play a role in K-semistability geometry. Suppose a complex reductive algebraic group $G$ acts on $(X,L)$. We show that every failure of $K$-semistability can be detected by a $G$-equivariant rational test configuration (see Section \ref{sec:equivariant}). The argument is by contradiction and takes two steps. Xia's uniqueness theorem \cite{Xia2021} implies that the optimal destabilizing geodesic ray of negative Mabuchi slope is fixed by a maximal compact subgroup of $G$. Then Trusiani's equivariant entropy approximation produces an algebraic degeneration with negative generalized Futaki invariant \cite{Xia2021,Li2022,Trusiani2026}. In the Fano setting the role of symmetry was previously also studied by Datar--Székelyhidii and Z. Zhuang. But we need to point out that Zhuang's semistability theorem allows an arbitrary algebraic group \cite[Theorem~1.1]{Zhuang2021}.

We end this paper by proposing a few problems for future research in Section \ref{subsec:questions}.


\hfill\\
\textbf{Use of AI.} ChatGPT was used during the preparation of this manuscript. It helped us to run the ODE analysis in Liu's example, produced the delicate toric example and suggested the clever Lemma \ref{lem:compact-projection} (which inspired us to prove Theorem \ref{thm:equivariant-Kss}). We have verified all AI-produced contents and take responsibility for the correctness of this work.

\section{Preliminaries}\label{sec:preliminaries}
Here we collect some terminologies and tools that will be used throughout this article.

Let $X$ be a complex projective manifold of dimension $n$, and let $L$ be an ample $\mathbb Q$-line bundle. Choose a Kähler form $\omega\in c_1(L)$. Our curvature conventions are
\[
 d^c=\frac{\sqrt{-1}}{4\pi}(\bar\partial-\partial),\qquad
 dd^c=\frac{\sqrt{-1}}{2\pi}\partial\bar\partial,
\]
so the volume and mean scalar curvature are
\begin{equation}\label{eq:volume-mean}
 V=L^n=\int_X\omega^n,\qquad
 \overline S=\frac{n\,c_1(X)\cdot L^{n-1}}{V}.
\end{equation}
We use complex scalar curvature $S(\omega)=\operatorname{tr}_\omega\Ric(\omega)$, where $\Ric(\omega)=-dd^c\log\omega^n$.

\subsection{Test configurations and the generalized Futaki invariant}

Following \cite{BHJ17,BBJ18}, we recall some standard conventions in the field of K-stability. A normal ample rational test configuration for $(X,L)$ is a flat projective family $\pi:\mathcal X\to\mathbb A^1$ with normal total space and a relatively ample $\Q$-line bundle $\mathcal L$. A $\C^*$-action on $\mathcal X$ covers the standard action on $\mathbb A^1$, lifts to $\mathcal L$, and gives an equivariant identification away from the central fibre,
\[
 (\mathcal X,\mathcal L)|_{\mathbb A^1\setminus\{0\}}
 \simeq (X,L)\times(\mathbb A^1\setminus\{0\}).
\]

After passing to a birational model we also use relatively semiample test configurations, which preserves the associated invariants appearing below. We denote by $(\overline{\mathcal X},\overline{\mathcal L})$ the compactified test configuration, obtained by gluing a copy of $(X,L)$ at infinity.

The generalized Futaki invariant is
\begin{equation}\label{eq:Fut-intersection}
 \Fut(\mathcal X,\mathcal L)
 =\frac{1}{V}\left(
 K_{\overline{\mathcal X}/\Pj^1}\cdot\overline{\mathcal L}^n
 +\frac{\overline S}{n+1}\overline{\mathcal L}^{n+1}
 \right).
\end{equation}

\begin{definition}\label{def:Kss}
The polarized manifold $(X,L)$ is $K$-semistable if $\Fut(\mathcal X,\mathcal L)\geq0$ for every normal ample rational test configuration. It is $K$-polystable if, in addition, equality occurs only for product configurations. The $\C^*$-action on $X$ in a product configuration may be nontrivial.
\end{definition}

As will be needed later, we also consider real-polarized test configurations. Its polarization is a real divisor class $\mathcal A$ that restricts to $c_1(L)$ on the general fibre. Formula~\eqref{eq:Fut-intersection} still makes sense, by extending to such classes using multilinearity. A real class is relatively ample if it lies in the relative ample cone. We also allow relatively semiample real classes, meaning finite positive real combinations of relatively semiample rational classes.

Real polarizations admit rational approximations, and \eqref{eq:Fut-intersection} is continuous in this process. So rational $K$-semistability gives $\mathrm{Fut}\geq 0$ for any real test configuration as well.

\subsection{K\"ahler potentials and their metric completions}

The space of smooth Kähler potentials is
\[
 \mathcal H_\omega=\{u\in C^\infty(X,\R):\omega_u:=\omega+dd^c u>0\}.
\]
For $1\leq p<\infty$, the $L^p$ Finsler norm at $u$ is defined as
\[
 \|\xi\|_{p,u}=\left(\frac1V\int_X|\xi|^p\omega_u^n\right)^{1/p},\ \xi\in C^\infty(X,\mathbb R).
\]
Write $d_p$ for the induced path metric, whose completion is denoted by $\mathcal E^p$ \cite{Darvas15,Darvas17}. We use the plurisubharmonic (psh) geodesic joining two potentials, given by the weak solution of the homogeneous complex Monge--Ampère equation. This also specifies the choice of geodesics in $\mathcal E^1$, where metric geodesics are not unique. We occationally use $\operatorname{MA}(u)=\omega_u^n/V$ to denote the normalized Monge--Ampère measure.

The Monge--Ampère energy $E$ and Aubin's functional $J$ are
\begin{align}
 E(u)&=\frac{1}{(n+1)V}\sum_{j=0}^n
        \int_X u\,\omega_u^j\wedge\omega^{n-j},\label{eq:AM-energy}\\
 J(u)&=\frac1V\int_Xu\,\omega^n-E(u).\label{eq:Aubin-J}
\end{align}
Note that $E$ is affine along geodesics. Adding a constant to $u$ translates $E$ by the same constant but leaves $J$ unchanged. On can find some dimensional constant $C>0$ such that \cite{Darvas15,DR},
\begin{equation}\label{eq:J-d1}
 C^{-1}J(u)-C\leq d_1(0,u)\leq C J(u)+C,\ u\in\mathcal E^1\cap E^{-1}(0).
\end{equation}

The space $(\mathcal E^2,d_2)$ is complete and CAT$(0)$ \cite{Darvas17}. For every $p\geq1$, one has the Buseman convexity:
\begin{equation}\label{eq:joint-metric-convexity}
 d_p(u_t,v_t)\leq(1-t)d_p(u_0,v_0)+t d_p(u_1,v_1),
 \qquad 0\leq t\leq1.
\end{equation}
For the case $p=1$, see \cite[Proposition~5.1]{BDL}. The general case is proved in \cite[Theorem~1.5]{ChenChengIII} and \cite{DarvasLu2020}. We will also use $d_1\leq d_2$, which follows from H\"older's inequality for the Finsler norms.

\subsection{The K-energy}

For a smooth closed real $(1,1)$-form $\chi$ on $X$, the associated twisted energy is
\[
 E_\chi(u)=\frac{1}{nV}\sum_{j=0}^{n-1}
 \int_Xu\,\chi\wedge\omega_u^j\wedge\omega^{n-1-j}.
\]
With the normalization $K(0)=0$, Mabuchi's K-energy takes the form
\begin{equation}\label{eq:Chen-Tian}
 K(u)=\Ent(\omega^n,\omega_u^n)+\overline S E(u)-nE_{\Ric(\omega)}(u),
\end{equation}
where the entropy term is
\[
 \Ent(\omega^n,\omega_u^n)
 =\frac1V\int_X\log\frac{\omega_u^n}{\omega^n}\,\omega_u^n.
\]
Along a smooth path $u_t$, the first variation of $K$ is
\begin{equation}\label{eq:M-first-variation}
 \frac{d}{dt}K(u_t)
 =-\frac1V\int_X\dot u_t\bigl(S(\omega_{u_t})-\overline S\bigr)
           \omega_{u_t}^n.
\end{equation}
Thus $u$ is a smooth critical point of $K$ precisely when $\omega_u$ has constant scalar curvature. Formula~\eqref{eq:Chen-Tian} extends $K$ to a lower semicontinuous, convex functional on $\mathcal E^1$ with values in $\R\cup\{+\infty\}$ \cite{BB,BDL}.

Every $u\in\mathcal E^1$ can be approximated by a smooth sequence $u_j\in \mathcal H_\omega$ with $d_1(u_j,u)\to0$ and $K(u_j)\to K(u)$. If a compact group preserves the reference metric $\omega$ and $u$, the sequence can be chosen to be invariant as well (cf. \cite[Lemma~3.1 and Theorem~4.7]{BDL}).

Also recall the Calabi energy:
\[
 \operatorname{Ca}_2(u)=\frac1V\int_X
 \bigl|S(\omega_u)-\overline S\bigr|^2\omega_u^n.
\]
By \cite[Theorem~1.2]{Chen09},
\begin{equation}\label{eq:Chen-support}
 K(v)\geq K(u)-d_2(u,v)\operatorname{Ca}_2(u)^{1/2},
 \qquad u,v\in\mathcal H_\omega.
\end{equation}
This will be used in Section \ref{sec:liu} to prove lower bounds for the K-energy.

We also use properness modulo automorphisms. If $c_1(L)$ contains a cscK metric and $G=\Aut^\circ(X,L)$, then for the normalized action on potentials one has
\begin{equation}\label{eq:reduced-properness}
 K(u)\geq\delta J_G(u)-C,\qquad
 J_G(u)=\inf_{g\in G}J(g\cdot u),\qquad \delta>0.
\end{equation}
See \cite[Theorem~1.5]{BDL20} and \cite{DR}. The converse also holds, by \cite{ChenCheng}.

\subsection{Slopes and non-Archimedean energies}

Let $u=(u_t)_{t\geq0}$ be a geodesic ray in $\mathcal E^1$ starting at $0$. Convexity of $K$ gives the radial K-energy
\begin{equation}\label{eq:radial-M}
 K\{u_t\}=\lim_{t\to\infty}\frac{K(u_t)}t\in\R\cup\{+\infty\}.
\end{equation}
Adding a linear function of time to $u_t$ does not change this number. It measures the linear growth of $K$ along the ray, but says nothing about a possible sublinear decrease when the slope is zero.

A test configuration determines a linearly bounded geodesic ray and a non-Archimedean metric. The energy completion of these metrics is denoted by $\mathcal E^{1,\NA}(L)$. Its elements correspond to maximal finite-energy rays, and its Mabuchi functional is denoted by $K^{\NA}$; see \cite{BHJ17,BHJ19,BJ1,BJ2,DX20}. We only need two facts about this correspondence. First, a ray of finite Mabuchi slope is maximal and satisfies
\begin{equation}\label{eq:Li-slope-inequality}
 K\{u_t\}\geq K^{\NA}(u^{\NA})
\end{equation}
by \cite[Theorems~1.2 and~5.3]{Li2022}. Second, on the ray of a normal ample test configuration,
\begin{equation}\label{eq:NA-Fut-correction}
 K\{u_t\}=K^{\NA}(\mathcal X,\mathcal L)
 \leq\Fut(\mathcal X,\mathcal L),
\end{equation}
with equality if the central fibre is reduced \cite{BHJ19,Li2022}. The slope formula for arbitrary maximal rays was proved by Boucksom--Jonsson \cite{BoucksomJonsson2025}; see also \cite{DarvasZhang2025}. The inequality in \eqref{eq:Li-slope-inequality} is enough for our discussion below.

\subsection{Entropy approximation and geodesic semistability}
\label{subsec:trusiani}

We now prove the radial characterization \eqref{eq:rad-K-geq0} of $K$-semistability  in the introduction. The key input is Trusiani's theorem, which allows us to choose a seuqnece of test configurations so that their NA K-energies converge as well.

\begin{theorem}[\cite{Trusiani2026}]\label{thm:NA-recovery}
For every $\phi\in\mathcal E^{1,\NA}(L)$ there is a sequence of rational ample test configurations whose metrics $\phi_j$ converge strongly to $\phi$ and whose non-Archimedean entropies converge to the entropy of $\phi$. In particular,
\[
 K^{\NA}(\phi_j)\longrightarrow K^{\NA}(\phi).
\]
If $G$ is a connected complex reductive group and $\phi$ is further $G$-invariant, we may choose the test configurations in this sequence to be $G$-equivariant.
\end{theorem}

Li first reduces the problem of approximating $\phi$ using big models \cite[Proposition~6.3]{Li2022}. Trusiani then approximates each big model by ample rational test configurations \cite[Theorem~B and Corollary~A]{Trusiani2026}.

\begin{corollary}\label{cor:Kss-geodesic}
A smooth polarized projective manifold is $K$-semistable if and only if $K\{u_t\}\geq0$ along every geodesic ray in $\mathcal E^1$.
\end{corollary}

\begin{proof}
By \cite{BHJ17}, K-semistability is equivalent to $K^{\NA}\geq0$ for all test configurations. Theorem \ref{thm:NA-recovery} extends this inequality to all of $\mathcal E^{1,\NA}(L)$. Then \eqref{eq:Li-slope-inequality} gives $K\{u_t\}\geq0$ for all geodesic rays in $\mathcal E^1$.

Conversely, suppose every ray has nonnegative slope. Apply this inequality to the ray induced from a test configuration. By \eqref{eq:NA-Fut-correction} we conclude that $(X,L)$ is K-semistable.
\end{proof}

\subsection{The Calabi ansatz}\label{subsec:Calabi-prelim}

On the $\Pj^1$-bundles that occur in Liu's example the Calabi ansatz reduces the cscK equation to an ordinary differential equation. We give the detailed calculation here for the convenience of the reader; in this way we will see how the numerical data are chosen in his example. For the general construction of Calabi ansatz we refer to \cite{ACGTF}, \cite[\S4.4]{Szebook} and \cite[Appendix~A.1]{ZZ22}.

Let $B=\prod_{i=1}^m C_i$ be a product of curves. On each $C_i$ choose a KE metric $\omega_i$ with $\int_{C_i}\omega_i=1$, and write $\beta_i=1-g(C_i)$, so that $\Ric(\omega_i)=2\beta_i\omega_i$. Consider a line bundle $N$ with $c_1(N)=\sum_i\delta_i[\omega_i]$ and form $X=\Pj_B(\mathcal O_B\oplus N)$, using the quotient convention. We choose a Hermitian metric $h$ on $N$ with curvature $\kappa=\sum_i\delta_i\omega_i$ and take $\omega_M=\sum_i\alpha_i\omega_i$ as our form on the base. We suppress pullbacks of these forms to $X$.

The complement of the infinity section is the total space of $N^{-1}$. On a punctured fibre let $s$ be the logarithm of the squared fibre norm. We take the fibre part of the potential to be a function $f$ of $s$. Where $f''>0$ the derivative $f'$ is strictly increasing, so we can use it as a coordinate $\tau$ and regard the second derivative as a function of $\tau$. Thus we write
\begin{equation}\label{eq:Calabi-variables}
 s=\log\|w\|_{h^{-1}}^2,\qquad
 \tau=f'(s),\qquad \varphi(\tau)=f''(s).
\end{equation}
In a local frame with $h=e^{-\psi}$ we have $s=\log|w|^2+\psi$, so $dd^cs=dd^c\psi=\kappa$. The one-form $\vartheta=d^cs$ thus satisfies $d\vartheta=\kappa$. On a circle in a fibre it restricts to $d\arg w/(2\pi)$ and has integral one, in accordance with our convention $dd^c=i\partial\bar\partial/(2\pi)$. Below, primes on $f$ denote derivatives in $s$, and primes on functions of $\tau$ denote derivatives in $\tau$.

Since $d\tau=f''(s)\,ds$, the two terms in $dd^cf=f'\kappa+f''ds\wedge d^cs$ take a particularly simple form in the momentum coordinate. We obtain
\begin{equation}\label{eq:Calabi-form}
 \omega=\omega_M+dd^cf(s)
 =\sum_i a_i(\tau)\omega_i+d\tau\wedge\vartheta,
 \qquad a_i(\tau)=\alpha_i+\delta_i\tau.
\end{equation}
The restriction of $\omega$ to the horizontal lift of the $i$th curve is $a_i\omega_i$, and its fibre part is $\varphi\,ds\wedge\vartheta$. Thus $\omega$ is positive precisely where all $a_i$ and $\varphi$ are positive. If $g_i=\omega_i(\cdot,J\cdot)$, the horizontal and fibre parts of the Riemannian metric are given by
\begin{equation}\label{eq:Calabi-metric}
 g_\omega=\sum_i a_i(\tau)g_i
       +\frac{d\tau^2}{4\pi\varphi(\tau)}
       +4\pi\varphi(\tau)\vartheta^2.
\end{equation}
The factors of $4\pi$ come from the choice of fibre coordinate. On a fibre, $s=\log|w|^2+\text{constant}$ and $\vartheta=d\arg w/(2\pi)$, so a radial segment has length element $|d\tau|/\sqrt{4\pi\varphi(\tau)}$.

For the curvature calculation, put
\[
 p(\tau)=\prod_i a_i(\tau),\qquad
 q(\tau)=\sum_i\beta_i\prod_{j\ne i}a_j(\tau),\qquad
 F(\tau)=p(\tau)\varphi(\tau).
\]
Here $p$ is the horizontal volume factor, and $q/p=\sum_i\beta_i/a_i$ records the contribution from the base curves. Since $n=m+1$, taking the top exterior power of \eqref{eq:Calabi-form} gives
\begin{equation}\label{eq:Calabi-volume}
 \omega^n=n!\,p(\tau)\,
 \omega_1\wedge\cdots\wedge\omega_m\wedge d\tau\wedge\vartheta.
\end{equation}
In the holomorphic fibre coordinate $w\ne0$, the density of $d\tau\wedge\vartheta$ along the fibre is proportional to $\varphi/|w|^2$. By \eqref{eq:Calabi-volume}, the metric determinant is therefore the product of the base densities times $p\varphi/|w|^2$, up to a constant. Taking $-dd^c$ of its logarithm and using $dd^c\log|w|^2=0$ gives
\begin{equation}\label{eq:Calabi-Ricci}
 \Ric(\omega)=\sum_i2\beta_i\omega_i-dd^c\log(p\varphi).
\end{equation}

It remains to take the trace of the last term. For any function $h=h(\tau)$, we have $d^ch=\varphi h'\vartheta$. Differentiating and using $d\vartheta=\kappa$, we get
\[
 dd^ch=\varphi h'\kappa+(\varphi h')'d\tau\wedge\vartheta.
\]
The horizontal trace of $\kappa$ is $\sum_i\delta_i/a_i=p'/p$. Taking the fibre trace as well, we obtain
\begin{equation}\label{eq:Calabi-trace}
 \operatorname{tr}_\omega(dd^ch)
 =\varphi h'\frac{p'}p+(\varphi h')'
 =\frac{(p\varphi h')'}p.
\end{equation}
For $h=\log F$ the numerator simplifies, since $p\varphi h'=F'$. We can now take the trace in \eqref{eq:Calabi-Ricci} to obtain
\begin{equation}\label{eq:Calabi-scalar}
 S(\omega)=2\sum_i\frac{\beta_i}{a_i}-\frac{F''}p
          =\frac{2q-F''}p.
\end{equation}
Thus prescribing the constant $\overline S$ amounts to solving $F''=2q-\overline S p$.

At the lower endpoint, suppose $\tau\to a$ as $w\to0$. For the fibre metric to extend smoothly and be nondegenerate there, $f-as$ must be smooth in $e^s$, with a positive linear term. Differentiation gives $\tau-a=ce^s+O(e^{2s})$ for some $c>0$. The identity $d\tau/ds=\varphi(\tau)$ then gives $\varphi(a)=0$ and $\varphi'(a)=1$.

Conversely, a smooth profile with this value and derivative at $a$ makes $1/\varphi-1/(\tau-a)$ smooth there. Integrating $ds=d\tau/\varphi$, we see that $s-\log(\tau-a)$ is smooth in $\tau-a$. Hence $e^s$ is $\tau-a$ times a smooth positive factor. Inverting gives $\tau-a$ as a smooth function of $e^s$ with positive linear term. Integrating $d(f-as)/ds=\tau-a$ then gives precisely the required behaviour in the coordinate $w$. At the upper endpoint $b$ we use $w^{-1}$ as the local coordinate and obtain $\varphi(b)=0$, $\varphi'(b)=-1$. Provided the horizontal factors are positive up to both ends, these conditions become
\begin{equation}\label{eq:Calabi-endpoints}
 F(a)=F(b)=0,\qquad F'(a)=p(a),\quad F'(b)=-p(b).
\end{equation}

\subsection{Toric metrics and the polytope functional}
\label{subsec:toric-prelim}

Our second example uses toric metrics. Here we recall some standard toric formulas from \cite{Guillemin,Abreu,DonaldsonToric} for our energy functionals. Let $P\subset\R^n$ be a Delzant polytope given by inequalities
$$\ell_j(x)=\langle m_j,x\rangle+\lambda_j\geq0,$$
where $m_j$ is the primitive inward lattice normal to the $j$th facet. We use lattice volume $dx$ on $P$ and lattice measure $d\sigma=dS/|m_j|$ on that facet. Write
\begin{equation}\label{eq:toric-linear}
 A_P=\frac{\int_{\partial P}d\sigma}{|P|},\qquad
 \mathcal L_P(v)=\int_{\partial P}v\,d\sigma-A_P\int_Pv\,dx.
\end{equation}
With our normalization $A_P$ is the mean scalar curvature. The functional $\mathcal L_P$ vanishes on affine functions if and only if the Futaki character of the torus is zero.

Use logarithmic coordinates $\xi_i=\log|z_i|^2$ on the dense orbit. In these coordinates a smooth torus-invariant metric has a strictly convex weight $\psi(\xi)$, whose Legendre transform $u=\psi^*$ is its symplectic potential. Its boundary behaviour is determined by Guillemin's potential
\[
 u_G=\sum_j\ell_j\log\ell_j.
\]
Indeed, $u-u_G$ is smooth up to the boundary of $P$, and $u$ satisfies the usual positivity conditions on each face. For every such metric, the pushforward of normalized volume by the moment map is $dx/|P|$.

Fix a reference symplectic potential $u_0$ and let $v=u^*-u_0^*$ be the corresponding difference of weights on the dense orbit. In terms of $u$, the Monge--Amp\`ere energy and the Mabuchi functional are
\begin{align}
 E(v)&=-\frac1{|P|}\int_P(u-u_0)\,dx,\label{eq:toric-E}\\
 K(v)&=\frac1{|P|}\left[-\int_P\log\det D^2u\,dx+
                    \mathcal L_P(u)\right]+C_0,\label{eq:toric-M}
\end{align}
where $C_0$ is fixed by the normalization $K(0)=0$ for the reference metric. When working on $P$ we also write $K(u)$ by abuse of notation.

Geodesics have a simple description in these coordinates. Affine interpolation between symplectic potentials gives the canonical geodesic, and $u_t=u_0+tf$ is a smooth geodesic ray whenever $f$ is smooth and convex on $P$. For rational convex piecewise affine $f$ the same construction gives the ray of a toric test configuration, with:
$$K\{u_t\}=\frac{\mathcal L_P(f)}{|P|}.$$
In Section \ref{sec:toric} we will construct a smooth nonaffine $f$ for which $\mathcal L_P(f)=0$. The linear term in \eqref{eq:toric-M} then stays constant along the ray.

\section{Revisiting Liu's fivefold}\label{sec:liu}

We investigate the projective bundle constructed \cite[Construction~3.7]{Liu26}. Liu's example involves curves of rather large genus and line bundles of large degree. Here we take the opportunity to explain why these numbers occur. The key point is deliberately construct an ODE solution to the cscK equation with a double zero in the interior of the momentum interval. We will then explicitly construct a family of smooth almost cscK metrics approaching this solution and study its Gromov--Hausdorff limit. We also explain from both analytic and algebraic viewpoints why in this example a genuine cscK metric cannot exist.

\subsection{How to build the projective bundle}

Let $C_0,C_1,C_2,C_3$ be smooth projective curves. On each $C_i$ choose two line bundles $M_i$ and $L_i$. For the moment we leave their degrees and the genera of the curves unspecified, writing
\[
 \alpha_i=\deg M_i,\qquad \delta_i=\deg L_i,\qquad
 \beta_i=1-g(C_i).
\]
On $B=\prod_i C_i$ let $M=\boxtimes_i M_i$ and $L=\boxtimes_i L_i$. Consider the projective bundle $X$ and the line bundle $A$ given by
\begin{equation}\label{eq:liu-variety}
 \pi:X=\Pj_B(\mathcal O_B\oplus L)\longrightarrow B,
 \qquad A=\mathcal O_X(1)\otimes\pi^*M.
\end{equation}
Write
\[
 \xi=c_1(\mathcal O_X(1)),\quad m=c_1(M),\quad
 \ell=c_1(L),\quad H=c_1(A)=\xi+\pi^*m.
\]
As a projective bundle, $X$ has two disjoint sections, which we denote by $D_0$ and $D_\infty$, respectively. In this convention their classes and normal bundles are
\begin{equation}\label{eq:liu-divisors}
 [D_0]=\xi-\pi^*\ell,\quad [D_\infty]=\xi,\quad
 N_{D_0/X}=L^{-1},\quad N_{D_\infty/X}=L.
\end{equation}
Moreover, one has
\begin{equation}\label{eq:liu-canonical}
 \xi^2=\xi\pi^*\ell,\qquad K_X=\pi^*K_B-D_0-D_\infty.
\end{equation}

We now apply the calculation of Section \ref{subsec:Calabi-prelim}. For each $C_i$ choose a KE metric $\omega_i$ with $\int_{C_i}\omega_i=1$, so $\Ric(\omega_i)=2\beta_i\omega_i$, and put
$$\omega_M=\sum_i\alpha_i\omega_i\text{ and } \kappa=\sum_i\delta_i\omega_i.$$
Choose a Hermitian metric on $L$ with curvature $\kappa$. Away from the two sections we have $s=\log\|w\|_{L^{-1}}^2$ and $dd^cs=\kappa$. Let $x$ denote the momentum coordinate in the ansatz
\begin{equation}\label{eq:liu-ansatz}
 \omega=\pi^*\omega_M+dd^cf(s),\qquad
 x=f'(s),\quad \phi(x)=f''(s),\quad F(x)=p(x)\phi(x),
\end{equation}
where
\begin{equation}\label{eq:liu-pq}
 \ell_i(x)=\alpha_i+\delta_ix,\qquad
 p(x)=\prod_i\ell_i(x),\qquad
 q(x)=\sum_i\beta_i\prod_{j\ne i}\ell_j(x).
\end{equation}
For $H$ the momentum interval has length one, the degree of $A$ on a fibre. We take $x=0$ on $D_0$ and $x=1$ on $D_\infty$. The degrees will be chosen so that all four $\ell_i$ stay positive on $[0,1]$, even when $\delta_i<0$. Positivity in the fibre direction requires
$$\phi>0\text{ on } (0,1).$$

At momentum $x$, the horizontal metric over $C_i$ is $\ell_i(x)g_i$. The formulas for the K\"ahler form, the Riemannian metric and the pushforward of normalized volume become
\begin{align}
 \omega&=\sum_i\ell_i(x)\omega_i+dx\wedge\vartheta,
 \qquad\vartheta=d^cs,\label{eq:liu-block}\\
 g_\omega&=\sum_i\ell_i(x)g_i+
 \frac{dx^2}{4\pi\phi(x)}+4\pi\phi(x)\vartheta^2,
 \label{eq:liu-metric}\\
 x_*\left(\frac{\omega^5}{\int_X\omega^5}\right)
 &=\frac{p(x)\,dx}{a_0},\qquad a_0=\int_0^1p(x)\,dx.
 \label{eq:liu-volume}
\end{align}
By \eqref{eq:Calabi-Ricci} the Ricci form is $\sum_i2\beta_i\omega_i-dd^c\log F$, since $F=p\phi$ is the profile-dependent factor in the determinant in holomorphic coordinates. Applying \eqref{eq:Calabi-trace} to $\log F$ gives
\[
 \operatorname{tr}_\omega(dd^c\log F)
 =\frac{F'}p\frac{p'}p+
   \left(\frac{F'}p\right)'=\frac{F''}p.
\]
The two terms containing $p'$ cancel. Adding the trace of the base curvatures gives
\begin{equation}\label{eq:liu-scalar}
 S(\omega)=\frac{2q-F''}{p}.
\end{equation}
For a smooth metric the endpoint conditions give $F(0)=F(1)=0$, $F'(0)=p(0)$ and $F'(1)=-p(1)$. Thus when we integrate \eqref{eq:liu-scalar} against the measure in \eqref{eq:liu-volume}, the integral of $-F''$ contributes $p(0)+p(1)$. In particular, the average of the scalar curvature of the class is
\begin{equation}\label{eq:liu-mean}
 \overline S=
 \frac{p(0)+p(1)+2\int_0^1q(x)\,dx}{a_0}.
\end{equation}
In this way we obtain the ODE for the cscK metric satisfying Calabi ansatz.

Assume that $F$ solves this ODE, namely,
\begin{equation}\label{eq:liu-endpoints}
 F''=2q-\overline S p,\qquad
 F(0)=F(1)=0,\quad F'(0)=p(0),\quad F'(1)=-p(1).
\end{equation}
The two conditions at $0$ already determine the solution of the differential equation. Integrating twice gives
\[
 F(x)=xp(0)+\int_0^x(x-y)(2q-\overline S p)(y)\,dy.
\]
By \eqref{eq:liu-mean} this solution has the required derivative at $1$, but the value $F(1)=0$ is a further condition on the data. A solution of all four boundary conditions gives a smooth cscK metric if $F>0$ on $(0,1)$. In Liu's example $F$ is positive there except at a single double zero.

To recover the genera of the $C_i$ and the degrees of $M_i$ and $L_i$, we start with a polynomial having the prescribed zeros and use the ODE to find the data. Before fixing the overall scale, take
\begin{equation}\label{eq:liu-target}
 \widehat F(x)=90x(1-x)(x^2-3x+1)^2.
\end{equation}
Of the two roots $(3\pm\sqrt5)/2$ of $x^2-3x+1$, only $\lambda=(3-\sqrt5)/2$ lies in $(0,1)$. Squaring the quadratic gives the desired double zero there. The factor $x(1-x)$ gives simple zeros at the endpoints, with $\widehat F'(0)=90$ and $\widehat F'(1)=-90$. To match these derivatives, choose the four linear functions
\[
 (\widehat\ell_0,\widehat\ell_1,\widehat\ell_2,\widehat\ell_3)
 =(1+29x,\ 6-5x,\ 3-2x,\ 5-2x),
\]
whose product $\widehat p$ equals $90$ at both endpoints. Each factor is positive throughout the interval. We may still multiply the individual factors by positive integers $t_i$. If $\ell_i=t_i\widehat\ell_i$ and $C=\prod_i t_i$, then $p=C\widehat p$. Taking $F=C\widehat F$ preserves the four endpoint conditions. In this normalization the polynomial $q$ becomes
\[
 \widehat q:=q/C=
 \sum_i\frac{\beta_i}{t_i}\prod_{j\ne i}\widehat\ell_j.
\]
It remains to determine $\overline S$ and the ratios $\beta_i/t_i$ from $\widehat F''=2\widehat q-\overline S\widehat p$.

Since $\widehat q$ has degree at most three, the coefficients of $x^4$ in $\widehat F''$ and $-\overline S\widehat p$ must agree. This gives $-2700=580\overline S$, hence $\overline S=-135/29$. The resulting cubic is
\begin{equation}\label{eq:liu-q}
 \widehat q(x)=\frac{\widehat F''+\overline S\widehat p}{2}
 =\frac{-48690-63045x+122985x^2-39060x^3}{58}.
\end{equation}
Evaluating $\widehat q$ at the root $r_i$ of $\widehat\ell_i$ isolates its $i$th summand, since all the others contain $\widehat\ell_i$. Thus
\[
 \frac{\beta_i}{t_i}=
 \frac{\widehat q(r_i)}{\prod_{j\ne i}\widehat\ell_j(r_i)},
 \qquad(r_0,r_1,r_2,r_3)=(-1/29,6/5,3/2,5/2).
\]
The four ratios are
\begin{equation}\label{eq:liu-ratios}
 \begin{aligned}
 \frac{\beta_0}{t_0}&=-\frac{3846510}{461999},&
 \frac{\beta_1}{t_1}&=-\frac{10590}{2327},\\
 \frac{\beta_2}{t_2}&=-\frac{75}{356},&
 \frac{\beta_3}{t_3}&=-\frac{45}{52}.
 \end{aligned}
\end{equation}
Since the $r_i$ are distinct and $\widehat q$ has degree at most three, these four values determine it. For each $i$ take $t_i$ to be the positive denominator of the corresponding ratio. Then $\beta_i$ is a negative integer and $C_i$ has genus $1-\beta_i>1$. The constant and linear coefficients of $t_i\widehat\ell_i$ give $\alpha_i$ and $\delta_i$. For instance, the first factor gives $\alpha_0=461999$ and $\delta_0=29\cdot461999$. The full set of data is
\begin{equation}\label{eq:liu-data}
\begin{array}{c|r|r|r}
 i&g(C_i)&\alpha_i=\deg M_i&\delta_i=\deg L_i\\ \hline
0&3846511&461999&13397971\\
1&10591&13962&-11635\\
2&76&1068&-712\\
3&46&260&-104.
\end{array}
\end{equation}
Thus the large integers in \cite{Liu26} arise when we clear the denominators of the four ratios.

To check ampleness of $A$, it is useful to allow any momentum interval $[a,b]\subset[0,1]$ with $a<b$. Its class on $X$ is
\begin{equation}\label{eq:liu-interval-class}
 \Omega_{[a,b]}=(b-a)\xi+\pi^*(m+a\ell).
\end{equation}
The integral of $dx\wedge\vartheta$ over a fibre is $b-a$, while the horizontal forms on $D_0$ and $D_\infty$ represent $m+a\ell$ and $m+b\ell$, respectively. These data give \eqref{eq:liu-interval-class}. For a smooth representative take $f(s)=as+(b-a)\log(1+e^s)$. Its momentum ranges from $a$ to $b$, and its fibre metric extends smoothly and positively over both sections. All horizontal coefficients are positive on $[a,b]$, so this gives a K\"ahler form in $\Omega_{[a,b]}$. Taking $[a,b]=[0,1]$, we see that $H$ is an integral K\"ahler class and hence $A$ is ample.

For later use we record the volume and the solution $F$ for the full interval.

\begin{lemma}\label{lem:liu-ode}
For the data in \eqref{eq:liu-data}, set $C=461999\cdot2327\cdot356\cdot52$. Then the volume polynomial is
\begin{equation}\label{eq:liu-p}
 p(x)=C(1+29x)(6-5x)(3-2x)(5-2x),
\end{equation}
with $a_0=1945C/6$, $H^5=120a_0$ and $\overline S=-135/29$. The unique solution of \eqref{eq:liu-endpoints} is
\begin{equation}\label{eq:liu-F}
 F(x)=90C\,x(1-x)(x^2-3x+1)^2.
\end{equation}
It is positive in the interior except for a double zero at
\begin{equation}\label{eq:liu-lambda}
 \lambda=\frac{3-\sqrt5}{2}.
\end{equation}
\end{lemma}

\begin{proof}
The factorization and the four boundary conditions follow from the construction. The values of $F(0)$ and $F'(0)$ determine $F$ uniquely once $F''$ is prescribed. To compute $a_0$, expand $\widehat p=90+2439x-4855x^2+2996x^3-580x^4$ and integrate on $[0,1]$. The integral is $1945/6$, and \eqref{eq:Calabi-volume} gives $H^5=5!a_0$. Finally, integrating the ODE and inserting the two endpoint derivatives gives \eqref{eq:liu-mean}, so the value $-135/29$ obtained above is indeed the mean scalar curvature.
\end{proof}

\begin{figure}[tb]
\centering
\includegraphics[width=.72\textwidth]{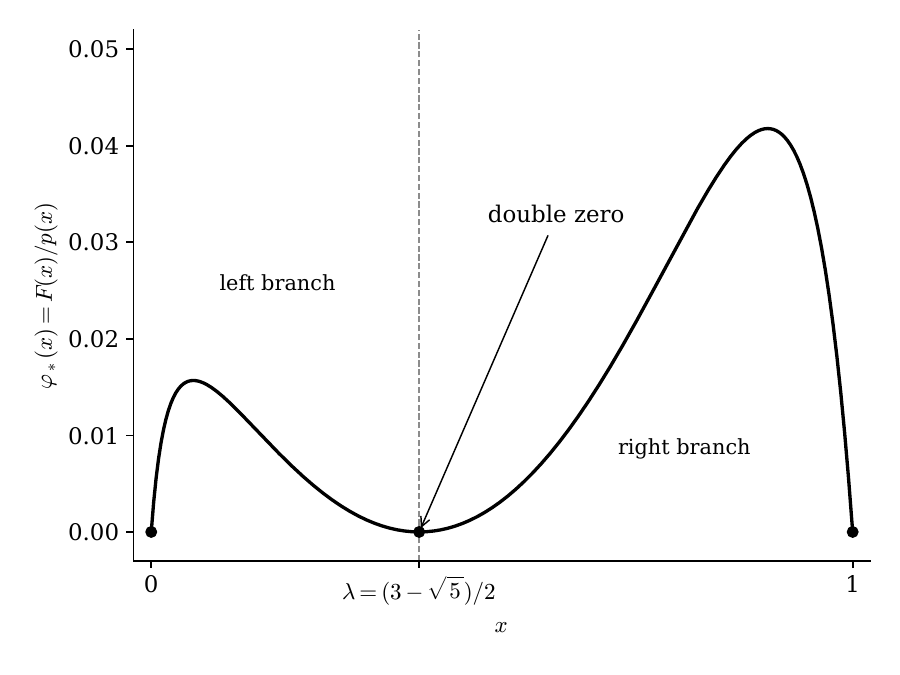}
\caption{The limiting momentum profile $F/p$. Its simple zeros at $x=0,1$ give smooth extensions across the two sections. The double zero at $\lambda$ gives a complete cusp on each side.}
\label{fig:calabi-profile}
\end{figure}

\subsection{Almost cscK metrics and the lower bound of K-energy}

The profile $\phi=F/p$ has the required endpoint behaviour and a single interior zero at $\lambda$. To approximate it by smooth metrics, take $h(x)=x^2(1-x)^2$ and put
\begin{equation}\label{eq:liu-regularization}
 F_\varepsilon=F+\varepsilon h,\qquad
 \phi_\varepsilon=F_\varepsilon/p,\qquad \varepsilon>0.
\end{equation}
Each $\phi_\varepsilon$ is positive in the interior and has the same endpoint derivatives as $F/p$. It therefore defines a smooth metric $\omega_\varepsilon$ in $H$. By \eqref{eq:liu-scalar},
\begin{equation}\label{eq:liu-almost}
 S(\omega_\varepsilon)-\overline S=-\varepsilon h''/p,
 \qquad
 \|S(\omega_\varepsilon)-\overline S\|_{L^\infty}=O(\varepsilon).
\end{equation}
The scalar curvatures therefore converge uniformly to $\overline S$. Next we argue that this family minimizes the K-energy.

\begin{proposition}\label{prop:liu-global-bound}
The Mabuchi functional is bounded below on $\mathcal E^1(X,H)$, and the metrics defined by \eqref{eq:liu-regularization} approach its infimum on this space. In particular, $(X,A)$ is $K$-semistable.
\end{proposition}

\begin{proof}
We first compute the infimum of K-energy among metrics satisfying the Calabi ansatz. In Legendre coordinates $u=f^*$ we have $u''=1/\phi$. Take $u_0=x\log x+(1-x)\log(1-x)$ as reference, with $K(u_0)=0$. Integrating the first variation along $u_t=(1-t)u_0+tu$ and integrating by parts twice in $x$ gives
\begin{equation}\label{eq:liu-mabuchi}
 a_0K(u)=\int_0^1F(u''-u_0'')\,dx
       -\int_0^1p\log\frac{u''}{u_0''}\,dx.
\end{equation}
Here $a_0=\int_0^1 p(x)\,dx$. The boundary terms in the integrations by parts vanish because $F$ and $p/u_t''$ agree to first order at both endpoints.

Fix $x\in(0,1)$ with $x\ne\lambda$. The part of the integrand that depends on $y=u''(x)$ is $Fy-p\log y$. It attains its minimum at $y=p/F$. After subtraction of the reference terms in \eqref{eq:liu-mabuchi}, this minimum is integrable. Indeed, the simple zeros of $F$ cancel the endpoint singularities of $u_0''$, and the double zero at $\lambda$ contributes only a logarithm. Denote the resulting lower bound for $K$ by $m_*$. Then
\[
 K(u)-m_*=
 \frac1{a_0}\int_0^1p\left(\frac{Fu''}{p}-1-
                    \log\frac{Fu''}{p}\right)dx\geq0.
\]
For $u_\varepsilon''=p/F_\varepsilon$ the ratio in the integrand is $F/F_\varepsilon$, which tends to one for $x\ne\lambda$ in the interior. When $0<\varepsilon\leq1$ this ratio lies between $F/(F+h)$ and one. Since $\log(F/(F+h))$ is integrable with respect to $p\,dx$, dominated convergence gives $K(u_\varepsilon)\to m_*$.

We now show that the infimum is the same over all finite-energy potentials,
$$
\inf_{v\in \mathcal E^1}K(v)=m_*.
$$
To apply \eqref{eq:Chen-support}, normalize the affine part of $u_\varepsilon-u_0$ so that its value and first derivative vanish at $0$. The endpoint singularities of $u_\varepsilon''$ and $u_0''$ cancel, leaving a difference that is uniformly bounded near both endpoints. Near $\lambda$ its absolute value is at most $C((x-\lambda)^2+\varepsilon)^{-1}+C$. Its integral is therefore $O(\varepsilon^{-1/2})$, and integrating once more gives $\|u_\varepsilon-u_0\|_\infty=O(\varepsilon^{-1/2})$. For the corresponding K\"ahler potential $\psi_\varepsilon$, affine interpolation in Legendre coordinates and the momentum measure in \eqref{eq:liu-volume} give
\begin{equation}\label{eq:liu-distance}
 d_2(0,\psi_\varepsilon)=
 \left(\frac1{a_0}\int_0^1|u_\varepsilon-u_0|^2p\,dx\right)^{1/2}
 =O(\varepsilon^{-1/2}).
\end{equation}
By \eqref{eq:liu-almost}, $\sqrt{Ca_2(\psi_\varepsilon)}$ is $O(\varepsilon)$. For any smooth potential $v\in\mathcal H_\omega$, the inequality \eqref{eq:Chen-support} at $\psi_\varepsilon$ and the triangle inequality give
\[
 K(v)\geq K(\psi_\varepsilon)
 -O(\varepsilon)d_2(v,0)-O(\sqrt\varepsilon).
\]
Letting $\varepsilon\to0$ gives $K(v)\geq m_*$. This bound further extends to any $v\in\mathcal E^1$ by \cite[Theorem 4.7]{BDL}. So by Corollary \ref{cor:Kss-geodesic} we verify that Liu's example is $K$-semistability.
\end{proof}

\subsection{The geometric limits}

Let us now examine the geometry of $\omega_\varepsilon$ as $\varepsilon\to0$. The ODE solution $\phi_*=F/p$ is positive on each of the intervals $(0,\lambda)$ and $(\lambda,1)$. As we will see, this property splits the manifold into two pieces, each of which admits a complete cscK metric, as in Figure \ref{fig:cusp}.

The leading term of $\phi_*$ at $\lambda$ determines the geometry of both ends. From \eqref{eq:liu-p} and \eqref{eq:liu-F} its quadratic coefficient is
\begin{equation}\label{eq:liu-cusp-coefficient}
 a_*:=\frac{F''(\lambda)}{2p(\lambda)}>0,\qquad
 \begin{aligned}
 p(\lambda)&=C(90+169\sqrt5),\\
 F''(\lambda)&=900C(\sqrt5-2).
 \end{aligned}
\end{equation}
Choose $x_-\in(0,\lambda)$ and $x_+\in(\lambda,1)$. To recover the potential from $\phi_*$, we integrate $ds/dx=1/\phi_*$ and $df/ds=x$, choosing the origin of $s$ separately on each interval. This gives
\begin{equation}\label{eq:liu-quadrature}
 s_\pm(x)=\int_{x_\pm}^x\frac{p(t)}{F(t)}\,dt,\qquad
 f_\pm(s_\pm(x))=\int_{x_\pm}^x\frac{t p(t)}{F(t)}\,dt.
\end{equation}
On the left interval $s_-$ increases from $-\infty$ at $0$ to $+\infty$ at $\lambda$. On the right interval $s_+$ increases from $-\infty$ at $\lambda$ to $+\infty$ at $1$. Each interval thus gives an inverse $x=x(s)$ on all of $\R$. A different choice of $x_-$ or $x_+$ adds a constant to $s$ on that interval, which simply rescales the fibres.

\begin{proposition}\label{prop:liu-cusps}
The potentials $f_-$ and $f_+$ in \eqref{eq:liu-quadrature} define complete cscK metrics of finite volume,
\[
 \omega_-\text{ on }X\setminus D_\infty,\qquad
 \omega_+\text{ on }X\setminus D_0,
\]
both of scalar curvature $\overline S$. Each has a Poincar\'e cusp at the missing section and extends across it as a closed positive current with zero Lelong numbers. Their respective classes are
\begin{equation}\label{eq:liu-cusp-classes}
 \Omega_-=\lambda\xi+\pi^*m,\qquad
 \Omega_+=(1-\lambda)\xi+\pi^*(m+\lambda\ell).
\end{equation}
Both are irrational.
\end{proposition}

\begin{proof}
On each open interval $p\phi_*=F$ satisfies \eqref{eq:liu-endpoints}, so the scalar curvature is $\overline S$. Near $0$ we have $\phi_*(x)=x+O(x^2)$, and near $1$ we have $\phi_*(x)=(1-x)+O((1-x)^2)$. By the endpoint calculation in Section \ref{subsec:Calabi-prelim}, the left metric extends smoothly across $D_0$ and the right one across $D_\infty$. We therefore need only understand the end at $x=\lambda$.

Write $r=x-\lambda$. Since $p(\lambda)>0$, the quotient $F/p$ has a Taylor expansion at $\lambda$. Denoting its cubic coefficient by $b_*$, we have
\[
 \phi_*(x)=a_*r^2+b_*r^3+O(r^4),\qquad
 \frac1{\phi_*(x)}=\frac1{a_*r^2}
                    -\frac{b_*}{a_*^2r}+O(1).
\]
Since $ds=dx/\phi_*(x)$, integrating the second expansion on either side of $\lambda$ gives
\begin{equation}\label{eq:liu-cusp-s}
 s=-\frac1{a_*r}-\frac{b_*}{a_*^2}\log|r|+c_\pm+O(r).
\end{equation}
It follows first that $r\sim-1/(a_*s)$. Substitution in the logarithmic term of \eqref{eq:liu-cusp-s} then gives $r=-1/(a_*s)+O(\log|s|/s^2)$. Integration of $df_\pm/ds=\lambda+r$ gives the asymptotics of the potential, while substitution in $f_\pm''=\phi_*(\lambda+r)$ gives those of its second derivative. Explicitly,
\begin{align}
 f_\pm(s)&=\lambda s-\frac1{a_*}\log|s|+c'_\pm
                    +O\!\left(\frac{\log|s|}{|s|}\right),
                    \label{eq:liu-cusp-potential}\\
 f_\pm''(s)&=\frac1{a_*s^2}
                    +O\!\left(\frac{\log|s|}{|s|^3}\right).
                    \label{eq:liu-cusp-profile}
\end{align}
For higher derivatives, note that differentiation in $s$ acts on functions of $r$ by $\phi_*(\lambda+r)\partial_r$. The double zero of $\phi_*$ and the asymptotic $r\sim-1/(a_*s)$ give one more factor of $|s|^{-1}$ in the error with each differentiation, with the same logarithmic factor.

Choose a local fibre coordinate $\zeta$ vanishing on the missing section and set $t=-\log|\zeta|^2$. On the left take $\zeta=w^{-1}$, so $s=t+\psi(z)$. On the right take $\zeta=w$, so $s=-t+\psi(z)$. Here $\psi$ is a smooth weight on the base. The term $\lambda s$ in \eqref{eq:liu-cusp-potential} contributes $\lambda\kappa$ away from the divisor, since $\log|\zeta|^2$ is pluriharmonic there. Adding a local potential for $\omega_M$ and discarding the pluriharmonic term gives a potential of the form
\begin{equation}\label{eq:liu-local-cusp-potential}
 P_D(z)-\frac1{a_*}\log t+R_\pm(z,t),\qquad
 R_\pm=O\!\left(\frac{\log t}{t}\right),
\end{equation}
where $dd^cP_D=\omega_D$ and the additive constant is included in $P_D$. The coefficients $\ell_i(\lambda)>0$ make $\omega_D$ positive along the divisor. In the normal direction we have
\[
 -dd^c\log(-\log|\zeta|^2)
 =\frac{i}{2\pi}\frac{d\zeta\wedge d\bar\zeta}
 {|\zeta|^2(-\log|\zeta|^2)^2}.
\]
Thus the leading term of the metric is
\begin{equation}\label{eq:liu-cusp-model}
 \omega_{\mathrm{mod}}=\omega_D+
 \frac{i}{2\pi a_*}\frac{d\zeta\wedge d\bar\zeta}
 {|\zeta|^2(-\log|\zeta|^2)^2}.
\end{equation}
Use a local coframe on the base together with $d\zeta/(\zeta t)$. By \eqref{eq:liu-cusp-profile}, the relative error in the vertical coefficient is $O(\log t/t)$. In the horizontal coefficients the error from replacing $x$ by $\lambda$ is $O(t^{-1})$. The base part of $ds$ is smooth and gives mixed coefficients of order $O(t^{-1})$ in this coframe. We conclude that
\[
 |\omega_\pm-\omega_{\mathrm{mod}}|_{\omega_{\mathrm{mod}}}
 =O\!\left(\frac{\log t}{t}\right).
\]
This bound also holds after any fixed number of covariant derivatives with respect to the model metric. In the cusp coframe the radial derivative is a constant multiple of $t\partial_t$, so the differentiated estimates after \eqref{eq:liu-cusp-profile} give the same decay. The coefficients are invariant in the circle direction and their dependence on the base is through smooth weights.

Any path approaching $x=\lambda$ has length at least the radial distance. Near this level the radial length integral satisfies
\[
 \int\frac{|dx|}{\sqrt{4\pi\phi_*(x)}}
 \sim\frac1{\sqrt{4\pi a_*}}\int\frac{|dr|}{|r|}=+\infty,
\]
whereas integration over the base and the circle gives the volume density $120p(x)\,dx$, integrable up to $\lambda$. Since the base is compact and the metric is smooth across the other section, each metric is complete and has finite volume.

To determine the classes of the two metrics, take the smooth reference forms on the same momentum intervals with fibre weights
\[
 f_{\mathrm{ref},-}(s)=\lambda\log(1+e^s),\qquad
 f_{\mathrm{ref},+}(s)=\lambda s+(1-\lambda)\log(1+e^s).
\]
These forms extend smoothly to $X$ in the classes $\Omega_{[0,\lambda]}$ and $\Omega_{[\lambda,1]}$, respectively. On the complement of each missing section, $f_\pm-f_{\mathrm{ref},\pm}$ is a global potential relative to the corresponding reference form. It is smooth at the other section and behaves as $-a_*^{-1}\log(-\log|\zeta|^2)+O(1)$ at the cusp. In particular it is locally bounded above and extends across the missing section as a quasi-psh potential. Its growth there is $o(|\log|\zeta||)$, so all its Lelong numbers vanish. The extended currents represent the reference classes, which are the classes in \eqref{eq:liu-cusp-classes} by \eqref{eq:liu-interval-class}.
\end{proof}

We now identify the pointed limits of the smooth metrics $\omega_\varepsilon$. Take a base point with momentum $x_-$ on the left or $x_+$ on the right. For each $\varepsilon$, rescale the fibres so that $s=0$ at this point. The inverse of the momentum coordinate is then
\[
 s_{\varepsilon,\pm}(x)=
 \int_{x_\pm}^x\frac{p(t)}{F(t)+\varepsilon h(t)}\,dt
\]
for $0<x<1$. On compact subintervals of $(0,\lambda)$ and $(\lambda,1)$ the integrand converges with all derivatives to $p/F$. Inverting on each side gives smooth convergence of $x(s)$ and hence of the metric coefficients. This convergence extends to the outer sections. Near $0$, for instance, $1/\phi_\varepsilon-1/x$ converges smoothly up to $0$. After integration, so does $s_{\varepsilon,-}-\log x$. Thus $e^{s_{\varepsilon,-}}$ is $x$ times a smooth factor that converges in $C^\infty$ to a positive function. The inverses converge smoothly at $0$ as in Section \ref{subsec:Calabi-prelim}. At $1$ the same argument uses $1-x$ and $e^{-s_{\varepsilon,+}}$.

Fix $R>0$ and take the base point on the left. In the limiting metric the radial distance from $x_-$ to $\lambda-\delta$ tends to infinity as $\delta\downarrow0$. Choose $\delta$ so this distance exceeds $R+1$. For small $\varepsilon$ the corresponding radial distance still exceeds $R$. By \eqref{eq:liu-metric}, every path from the base point to the level $x=\lambda-\delta$ has at least this length. The $R$-ball is therefore contained in the region of smooth convergence. With a base point on the right the same argument applies. We obtain smooth pointed convergence, and hence pointed Gromov--Hausdorff convergence, to $(X\setminus D_\infty,\omega_-)$ on the left and $(X\setminus D_0,\omega_+)$ on the right.

Together the two pointed limits account for the full volume of the fivefold. Integrating the momentum density on their respective intervals gives
\begin{equation}\label{eq:liu-volume-splitting}
 \Omega_-^5=120\int_0^\lambda p(x)\,dx,\qquad
 \Omega_+^5=120\int_\lambda^1p(x)\,dx,\qquad
 \Omega_-^5+\Omega_+^5=H^5.
\end{equation}
One gets the same integrals from smooth reference metrics in the two classes. The neck $|x-\lambda|<\delta$ has volume $120\int_{\lambda-\delta}^{\lambda+\delta}p(x)\,dx=O(\delta)$, uniformly in $\varepsilon$, since $p$ is independent of $\varepsilon$.

By \eqref{eq:liu-metric}, integrating the radial length element from $0$ to $1$ gives a lower bound for the length of every path from $D_0$ to $D_\infty$. A radial path at fixed angle in a single fibre realizes the bound. Thus the distance between the sections is
\begin{equation}\label{eq:liu-neck-length}
 L_\varepsilon=\int_0^1
 \sqrt{\frac{p(x)}{4\pi(F(x)+\varepsilon h(x))}}\,dx
 =\frac1{\sqrt{4\pi a_*}}\log(1/\varepsilon)+O(1).
\end{equation}
The logarithmic term comes from a neighbourhood of the double zero. Write $r=x-\lambda$. There $\phi_*(x)=a_*r^2+O(r^3)$ and $h(x)/p(x)=h(\lambda)/p(\lambda)+O(r)$. Setting $c=h(\lambda)/(a_*p(\lambda))>0$, we may replace the integrand near $\lambda$ by $(4\pi a_*)^{-1/2}(r^2+c\varepsilon)^{-1/2}$ with a uniformly bounded error. The integral of $(r^2+c\varepsilon)^{-1/2}$ over $[-\delta,\delta]$ is $\log(1/\varepsilon)+O(1)$. The rest of the neck-length integral stays bounded.

For the diameter, join any two points by going radially to $D_0$ and then along $D_0$, or take the corresponding route through $D_\infty$. The radial lengths of the two routes add up to $2L_\varepsilon$, so one of them has radial length at most $L_\varepsilon$. The metrics induced on the sections are independent of $\varepsilon$, and their diameters bound the remaining distance uniformly. The two sections themselves are $L_\varepsilon$ apart. Together these bounds give
\[
 \operatorname{diam}(X,g_{\omega_\varepsilon})=L_\varepsilon+O(1).
\]
As the diameter tends to infinity, the family has no compact Gromov--Hausdorff limit. The two pointed limits at $x_-$ and $x_+$ nevertheless occur in a single algebraic degeneration. Its central fibre consists of their two compactifications joined along the common divisor at infinity.

\subsection{Deformation to the normal cone}

The same polynomial $F$ that determines the momentum profile also computes the generalized Futaki invariant in a family of test configurations. Take the deformation to the normal cone of $D_0$ \cite{RossThomas}, with total space
\begin{equation}\label{eq:liu-dnc}
 \rho:\mathcal X=\Bl_{D_0\times\{0\}}(X\times\mathbb A^1)
 \longrightarrow X\times\mathbb A^1,
 \qquad P=\operatorname{pr}_X\circ\rho.
\end{equation}
Write $Y_-=E$ for the exceptional divisor and $Y_+$ for the strict transform of $X\times\{0\}$. The total space is smooth. Its central fibre is the reduced union $Y_-\cup_DY_+$ of two copies of $X$. Their intersection $D$ is the infinity section on $Y_-$ and the zero section on $Y_+$, precisely the sections missing from the two pointed limits.

For $0<c<1$ consider the real divisor class
\begin{equation}\label{eq:liu-real-class}
 \mathcal L_c=P^*H-cE.
\end{equation}
This class is rational when $c$ is rational. Its restriction to $Y_+$ is $H-c[D_0]$. On $Y_-$ it has fibre degree $c$ and restricts to $m$ on the zero section. In terms of the interval classes in \eqref{eq:liu-interval-class}, we get
\begin{equation}\label{eq:liu-restrictions}
 \mathcal L_c|_{Y_-}=\Omega_{[0,c]},\qquad
 \mathcal L_c|_{Y_+}=\Omega_{[c,1]}.
\end{equation}
The two restrictions agree on $D$. Both are ample because the horizontal coefficients are positive throughout $[0,1]$. Thus $\mathcal L_c$ is relatively ample for rational $c$, and convexity of the relative ample cone gives the same conclusion for real $c\in(0,1)$. At $c=\lambda$ the restrictions are the cusp classes $\Omega_-$ and $\Omega_+$ of Proposition \ref{prop:liu-cusps}. By adjunction, $K_{\mathcal X/\mathbb A^1}|_{Y_\pm}=K_{Y_\pm}+D$, with $D$ the common divisor at infinity.

\begin{proposition}\label{prop:liu-futaki}
For the deformation above and $0<c<1$, the generalized Futaki invariant is
\begin{equation}\label{eq:liu-futaki}
 \Fut(\mathcal X,\mathcal L_c)=\frac{F(c)}{a_0}
 =\frac{108}{389}\,c(1-c)(c^2-3c+1)^2.
\end{equation}
Its only zero in $(0,1)$ is $c=\lambda$. In particular it is positive at every rational parameter in this interval.
\end{proposition}

\begin{proof}
Compactify the blowup over $\Pj^1$ to compute the two intersection numbers in \eqref{eq:Fut-intersection}. Put $U(c)=\int_0^c(c-x)p(x)\,dx$. The projective-bundle relation gives
\[
 \mathcal L_c^6=-720U(c),\qquad
 K_{\overline{\mathcal X}/\Pj^1}\cdot\mathcal L_c^5
 =120\left[cp(0)+2\int_0^c(c-x)q(x)\,dx\right].
\]
For the first formula, differentiating in $c$ gives $-6E\cdot\mathcal L_c^5$, and $E\cdot\mathcal L_c^5=120\int_0^cp(x)\,dx$ by the restriction to $Y_-$. Integration from $0$ to $c$ gives $-720U(c)$. For the second intersection one uses the same restriction together with $K_{\overline{\mathcal X}/\Pj^1}=P^*K_X+E$. Substitution in \eqref{eq:Fut-intersection} now gives
\[
 a_0\Fut(\mathcal X,\mathcal L_c)
 =cp(0)+\int_0^c(c-x)(2q-\overline S p)(x)\,dx=F(c).
\]
Indeed, the expression on the right has second derivative $2q-\overline S p$, value zero at $0$ and derivative $p(0)$ there. These are exactly the initial data that determine $F$ in \eqref{eq:liu-endpoints}.
\end{proof}

In particular, the generalized Futaki invariant vanishes at an irrationally polarized test configuration. If we include such objects in the definition of K-(poly)stability, then Liu's example is \emph{not} a counterexample to the classical YTD conjecture. If the reader is also interested in the K\"ahlerian YTD conjecture \cite{DervanRoss2017,SjostromDyrefelt2020}, then Liu's example is not a counterexample in that setting either.

\subsection{Non-existence of cscK}

Note that the real test configuration $(\mathcal X,\mathcal L_\lambda)$ gives rise to a geodesic ray, say $\{\psi_t\}$. This ray is non-trivial, in the sense that $J_T\{\psi_t\}>0$, as the test configuration is not of product type. But one has $K\{\psi_t\}\leq \mathrm{Fut}(\mathcal X,\mathcal L_\lambda)=0$ (by \eqref{eq:NA-Fut-correction}). In view of \eqref{eq:reduced-properness}, this shows that Liu's fivefold does not admit a cscK metric in the given class.

We can also directly check Liu's fivefold is not uniformly reduced K-stable. In \cite{Liu26}, this step uses more complicated argument, which is unnecessary. Indeed, take a sequence of rational parameters $c$ tending to $\lambda$. Then
\[
 \frac{\Fut(\mathcal X,\mathcal L_c)}
 {J_T^{\NA}(\mathcal X,\mathcal L_c)}
 =\frac{F(c)}{\min\{U(c),V(c)\}}\longrightarrow0
 \qquad(c\to\lambda).
\]
The denominator tends to a positive number, whereas $F$ has a double zero at $\lambda$.

However, to prove K-polystability for this example, as asserted in \cite{Liu26}, one would have to control \emph{all} rational test configurations, not only these from deformation to the normal cone. Our argument for semistability and nonexistence of a cscK metric is independent of that assertion. This still leaves open the question on how to effectively check stability notions for such examples. The problem can be solved if one can exploit the symmetry of $X$ to show that it is enough to only check $(\mathcal X,\mathcal L_c)$.

\section{A K-semistable surface with unbounded K-energy}
\label{sec:toric}

\subsection{Statement of the result}
On Liu's fivefold the $K$-energy is bounded from below. It is natural wonder if this always holds for a K-semistable manifold. We now construct a toric surface to show that this can fail. This also answers a question proposed in \cite[p.~3]{ChenChengIII}.

\begin{theorem}\label{thm:toric-example}
There is a smooth toric surface $X$, obtained by blowing up $\Pj^2$ at thirty-three successive torus-fixed points, with an ample line bundle $L$ having the following properties.
\begin{enumerate}
\item $(X,L)$ is $K$-semistable.
\item For each fixed smooth reference metric in $c_1(L)$ there is a constant $C$ such that
\begin{equation}\label{eq:toric-full-lower}
 K(v)\geq-2\log(1+J(v))-C,
 \qquad v\in\mathcal E^1(X,c_1(L)).
\end{equation}
\item There is a smooth torus-invariant geodesic ray $v_t$ along which
\begin{equation}\label{eq:toric-ray-asymptotic}
 K(v_t)=-c\log t+o(\log t),\qquad c=0.4118997812\ldots>0,
\end{equation}
and $J(v_t)$ grows linearly in $t$.
\end{enumerate}
In particular, $K$ is unbounded below on this surface, and the logarithmic order of the bound in \eqref{eq:toric-full-lower} is attained along a ray.
\end{theorem}

Recall the two terms in the toric formula \eqref{eq:toric-M}. To bound the linear part of $K$ from below we will choose the polytope $P$ so that $\mathcal L_P$ is nonnegative on convex functions. We also want $\mathcal L_P(f)=0$ for some smooth convex $f$ whose Hessian is nonzero on a set of positive area. Along $u_0+tf$, only the logarithmic determinant can then decrease. We first describe the surface by a sequence of blowups. The exact parameters for its moment polytope and the verification of $\mathcal L_P\geq 0$ are in Appendix \ref{app:toric-code}.

\subsection{The polarized surface as a series of blowups of $\mathbb P^2$.}
\label{app:blowup}

Start with the three primitive generators $u=(1,0)$, $v=(0,1)$ and $w=(-1,-1)$ of the fan of $\Pj^2$. Blowing up the fixed point of a smooth cone inserts the sum of its two generators. First blow up the three fixed points, inserting $v+w$, $w+u$ and $u+v$. The next two blowups insert $v+(v+w)$ and $u+(w+u)$. In this order the new generators are
\[
 (-1,0),\quad(0,-1),\quad(1,1),\quad(-1,1),\quad(1,-1).
\]
At this stage each quadrant is bounded by coordinate rays and contains one diagonal ray.

We can now make the same seven blowups in each quadrant. For a choice of signs $\varepsilon=(\varepsilon_1,\varepsilon_2)\in\{\pm1\}^2$, the generators to insert, in order, are
\[
 (k\varepsilon_1,\varepsilon_2),\quad k=2,\ldots,6,
 \qquad (11\varepsilon_1,2\varepsilon_2),\qquad
 (16\varepsilon_1,3\varepsilon_2).
\]
Each of the first five generators is obtained by adding $(\varepsilon_1,0)$ to the preceding generator, starting from the diagonal. For the last two, it suffices to look in the first quadrant. There $(11,2)=(6,1)+(5,1)$ and $(16,3)=(11,2)+(5,1)$, and in each sum the two rays are adjacent. Reflection gives the other three quadrants. This accounts for all $5+4\cdot7=33$ blowups at smooth torus-fixed points, so $\rho(X)=34$ and $K_X^2=-24$.

The polarization $L$ is obtained by multiplying the rational divisor class in Appendix \ref{app:blowup-data} by its common denominator $N$. There we give the coefficients in the blowup basis and check ampleness by computing the degrees on the invariant curves. The choice of those coefficients is easier to understand from the polytope.

\subsection{The moment polytope}\label{subsec:toric-polytope}

\begin{figure}[tb]
\centering
\includegraphics[width=.72\textwidth]{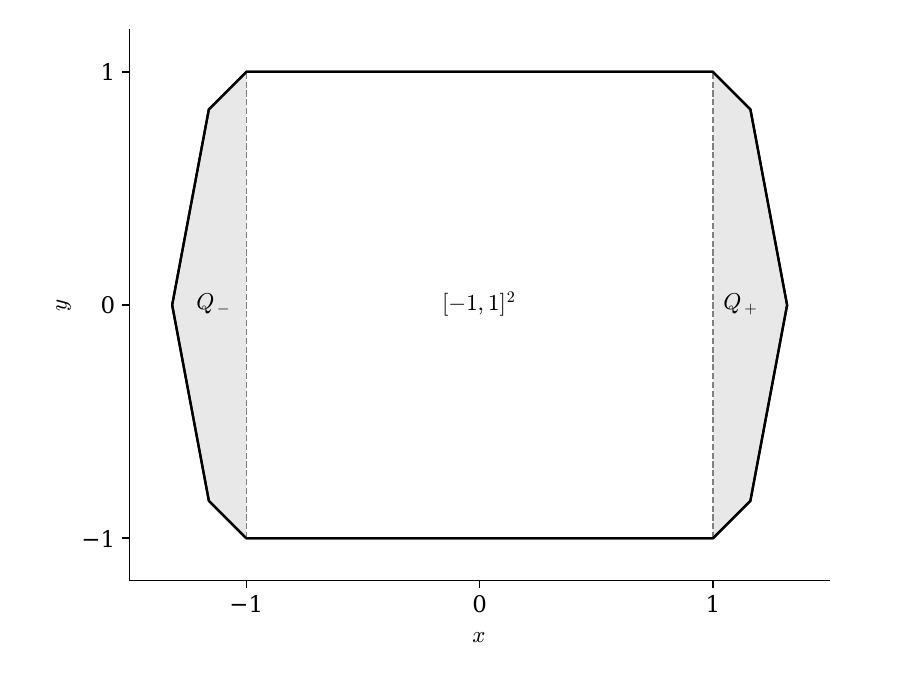}
\caption{The moment polytope $P$ before dilation by $N$. The dashed segments mark where the caps meet the square. Except for their endpoints these segments are interior to $P$, so they carry no boundary measure.}
\label{fig:toric-polytope}
\end{figure}

The integral moment polytope of $L$ is $NP$. Before dilation, $P$ is the square $[-1,1]^2$ with two caps, one on each vertical side (Figure \ref{fig:toric-polytope}). It is symmetric about both axes. Subtracting $(1,0)$ from the points of the right cap gives
\[
 Q=\{(x,y):-1\leq y\leq1,\quad 0\leq x\leq R(y)\},
\]
where $R$ is even and piecewise affine. The nine vertices listed in Appendix \ref{app:cap-proof} trace the upper half of the outer boundary from the upper endpoint of the vertical edge at the tip to the square. The tip lies about $0.318$ units beyond the square.

In order from the right vertical edge to the top edge, the primitive outward normals are
\begin{equation}\label{eq:toric-normal-chain}
 (1,0),\ (6,1),\ (11,2),\ (16,3),\ (5,1),\ (4,1),\
 (3,1),\ (2,1),\ (1,1),\ (0,1).
\end{equation}
These rays and their reflections in the coordinate axes give the fan just constructed. Consecutive normals in the displayed list have determinant one. The coordinates in the appendix give rational vertices and strictly positive edge lengths, so $P$ is Delzant. One can recover the class of $L$ from the support function of $NP$ by following the same sequence of blowups. We give this calculation in Appendix \ref{app:blowup-data}.

The two conditions on the shape of the cap come from comparing boundary and area integrals. On an outer edge with primitive normal $(p,q)$, $p>0$, the lattice measure is $w(y)\,dy=dy/p$. The base $x=0$ of $Q$ contributes no boundary measure because it lies along the seam with the square. Thus the contribution we assign to the cap is
\begin{equation}\label{eq:cap-functional}
 \mathcal L_Q(v)=\int_{-1}^1v(R(y),y)w(y)\,dy
 -\int_{-1}^1\int_0^{R(y)}v(x,y)\,dx\,dy.
\end{equation}
We choose the cap so that its outer boundary measure and its area measure agree in mass and first moments. In terms of $R$ and $w$ this amounts to
\begin{equation}\label{eq:cap-moments}
 \int_0^1R\,dy=\int_0^1w\,dy,\qquad
 \int_0^1R^2\,dy=2\int_0^1Rw\,dy.
\end{equation}
The first identity matches the masses. Integrating $x$ across a horizontal slice of the cap gives the second identity for the $x$-moments, while the $y$-moments vanish by symmetry. Together these conditions say that
\begin{equation}\label{eq:cap-affine}
 \mathcal L_Q(a)=0\qquad\hbox{for every affine function }a.
\end{equation}
The top and bottom edges of the square have total lattice length four, equal to the area of the square. Adding the two caps and using their mass identities gives $\int_{\partial P}d\sigma=|P|$. Thus $A_P=1$ in \eqref{eq:toric-linear}.

\subsection{Positivity on convex functions}

We next show that a continuous convex function on $P$ makes a nonnegative contribution on each cap. In dimension two it suffices to test functions of the form $\ell_+=\max\{0,\ell\}$ with $\ell$ affine. We call these functions hinges.

\begin{lemma}\label{lem:hinge-reduction}
Let $Q\subset\R^2$ be a compact convex polytope with nonempty interior. Give its boundary a measure $d\sigma$ with constant nonnegative density on each edge and no mass at the vertices. Assume that
\[
 \mathcal L(v)=\int_{\partial Q}v\,d\sigma-A\int_Qv\,dx,
 \qquad A>0,
\]
vanishes on affine functions. If $\mathcal L(\ell_+)\geq0$ for every affine $\ell$, then $\mathcal L(v)\geq0$ for every continuous convex $v$ on $Q$.
\end{lemma}

\begin{proof}
Subdivide the edges of $Q$, retaining all vertices, and let the mesh tend to zero. For the $m$th subdivision let $q_m$ be the convex envelope of the boundary values of $v$ at the nodes. Since $v$ is convex, $v\leq q_m$ throughout $Q$. On the boundary, $q_m$ interpolates $v$ linearly between consecutive nodes, and hence converges uniformly to $v$ there.

Triangulate the affine regions of $q_m$ using their vertices, all of which are boundary nodes. Every interior edge of this triangulation is a full chord of $Q$. Across each such chord the gradient of $q_m$ jumps by a nonnegative multiple of an oriented normal. Choose a hinge with precisely this jump. Its crease in $Q$ is the chord itself, so subtracting it leaves the jumps on the other chords unchanged. After subtracting one such term for each chord we are left with an affine function. This gives
\[
 q_m=a_m+\sum_e c_e(\ell_e)_+,\qquad c_e\geq0,
\]
with $a_m$ affine. The hypotheses give $\mathcal L(q_m)\geq0$ term by term. Thus $A\int_Qv\leq A\int_Qq_m\leq\int_{\partial Q}q_m\,d\sigma$. Passing to the limit in the boundary integral proves the claim.
\end{proof}

For the cap $Q$, a chord with endpoints on two prescribed edges is parametrized by their positions along the edges. Both parameters range over $[0,1]$. With the normalization in Appendix \ref{app:cap-proof}, $\mathcal L_Q(\ell_+)$ has degree at most two in each parameter. For $152$ pairs of edges, nonnegativity follows from the Bernstein coefficients. The remaining pair is covered by \eqref{eq:exceptional-hinge}. Applying the lemma gives
\begin{equation}\label{eq:cap-convex-positive}
 \mathcal L_Q(v)\geq0\text{ for any } v\text{ continuous and convex on }Q.
\end{equation}

Write $B=[-1,1]^2$ for the central square and $Q_\pm$ for the right and left caps. Since $A_P=1$ and the seams have zero boundary measure, splitting the integral over these three pieces gives
\begin{align*}
 \mathcal L_P(v)={}&\int_{-1}^1
 \left[v(x,-1)+v(x,1)-\int_{-1}^1v(x,y)\,dy\right]dx\\
 &+\mathcal L_{Q_+}(v)+\mathcal L_{Q_-}(v).
\end{align*}
For each $x$, convexity bounds $v(x,y)$ above by the chord joining its values at $y=-1$ and $y=1$. Integrating in $y$ shows that the expression in brackets is nonnegative. The two cap terms are nonnegative by \eqref{eq:cap-convex-positive}, so
\begin{equation}\label{eq:polytope-positive}
 \mathcal L_P(v)\geq0\text{ for any }v\text{ continuous and convex on }P.
\end{equation}
Dilation gives the same inequality on $NP$.

\subsection{A smooth ray with logarithmic decrease}

The proof of \eqref{eq:polytope-positive} also tells us how to get equality. If $f$ depends only on $x$, it is constant on each vertical segment in the square, so the chord inequality is an equality there. If $f$ is affine on each cap, both cap terms vanish by \eqref{eq:cap-affine}. We can still make $f$ strictly convex in $x$ on a strip inside the square. This is where the decrease of the K-energy will come from.

Take $u_0=u_G$ as reference. Choose a smooth function $\rho$ positive on $(-1/2,1/2)$ and zero outside this interval. Solve $g''=\rho$ with $g(0)=g'(0)=0$ and set $f(x,y)=g(x)$. This function is smooth and convex, and it is affine on each cap since its Hessian is supported in $|x|\leq1/2$. Hence
\begin{equation}\label{eq:toric-kernel}
 \mathcal L_P(f)=0.
\end{equation}
On the smooth invariant geodesic ray $u_t=u_0+tf$, the linear term of the Mabuchi functional is therefore constant. For the determinant term, put $H_0=(D^2u_0)^{-1}$. Since $D^2f=\rho e_1e_1^T$ has rank at most one, the matrix determinant lemma applied to $D^2u_0+tD^2f$ gives
\begin{equation}\label{eq:toric-determinant-ray}
 K(u_t)-K(u_0)=-\frac1{|P|}\int_P
 \log(1+t\rho(x)H_0^{11}(x,y))\,dx\,dy.
\end{equation}
In the interior of $P$, $\rho H_0^{11}$ is bounded and is positive exactly on the strip $(-1/2,1/2)\times(-1,1)$, of area $2$. Dividing the logarithm in \eqref{eq:toric-determinant-ray} by $\log t$ gives a function tending pointwise to the indicator of this strip. The bound on $\rho H_0^{11}$ gives a uniform bound on the quotient for $t\geq2$, so dominated convergence yields
\begin{equation}\label{eq:toric-log-coefficient}
 \lim_{t\to\infty}\frac{K(u_t)}{\log t}=-\frac2{|P|}
 =-0.4118997812\ldots.
\end{equation}
Thus the coefficient of $\log t$ in $-K(u_t)$ is the fraction of the area of $P$ on which $D^2f$ is nonzero. Along this ray $K$ tends to $-\infty$ with zero slope at infinity. The strict convexity of $f$ in $x$ on the strip rules out a piecewise affine function, as would be required for a toric test configuration. So far we have worked on $P$. By rescaling, we prove \eqref{eq:toric-ray-asymptotic} in $c_1(L)$.

It remains to compare $t$ with $J(v_t)$, where $v_t=u_t^*-u_0^*$. Since $f\geq0$, Legendre duality gives $v_t\leq0$, and equality is attained at a point whose reference momentum has $x=0$, where $f=0$. Hence $\sup_Xv_t=0$. By \eqref{eq:toric-E}, $E(v_t)=-t|P|^{-1}\int_Pf\,dx$. The reference mean of a psh potential with supremum zero is uniformly bounded, so \eqref{eq:Aubin-J} gives
\[
 J(v_t)=\frac{t}{|P|}\int_Pf\,dx+O(1).
\]
The integral of $f$ is positive. The same computation, after rescaling, then gives linear growth of $J$ along the ray in $c_1(L)$.

Note that the ray constructed above is not induced from a test configuration. In fact, for any ray $\{u_t\}$ from a test configuration one can show that
$$
K(u_t)=K\{u_t\}t+O(1).
$$
So the ray in our toric setting is `transcendental', in some sense. We expect that the same phenomenon can also occur when $(X,L)$ is K-unstable (cf. \cite{Sz08}). We leave this investigation to the interested reader.

\subsection{A logarithmic lower bound on the full finite-energy space}

It remains to establish the lower bound in Theorem \ref{thm:toric-example} for an arbitrary potential in $\mathcal E^1$. The idea is to first prove the lower bound for toric invariant potentials, and then extend the estimate to $\mathcal E^1$ using the following general result that could be of independent interest.

\begin{lemma}\label{lem:compact-projection}
Suppose a compact group $W$ of holomorphic automorphisms acting on a compact K\"ahler manifold $(X,\omega)$ that preserves the background metric $\omega$, and let $F:[0,\infty)\to\R$ be continuous and nonincreasing. If $K(u)\geq F(J(u))$ for every smooth W-invariant potential in $\mathcal H_\omega$, then the inequality holds for every $u\in\mathcal E^1$.
\end{lemma}

\begin{proof}
Given a smooth potential $v$, consider the set
\[
 C_v=\{u\in\mathcal E^2:K(u)\leq K(v),\ J(u)\leq J(v)\}.
\]
It contains $v$ and is closed and geodesically convex in the complete CAT$(0)$ space $(\mathcal E^2,d_2)$, since $K$ is lower semicontinuity and both $K$ and $J$ are geodesic convexity \cite{BDL}.

Let $b$ be the metric projection of $0$ onto $C_v$ (i.e., $b\in C_v$ is the nearest point to $0$, which is unique by the CAT$(0)$ property). Since $\omega$ is $W$-invariant, so is $K$ and $J$-functionals. Thus $C_v$ is $W$-invariant. By uniqueness of the nearest point, $b$ is $W$-invariant as well.

The projection $b$ need not be smooth, but we can approximate by smooth ones. And we claim that this approximation can be made $W$-invariant as well. Indeed, following \cite[Lemma 3.1]{BDL}, approximate its Monge--Amp\`ere density by smooth positive densities with convergent entropies, then average over the group. The limiting density is invariant, so Jensen's inequality and lower semicontinuity give convergence of entropy after averaging as well. The normalized Monge--Amp\`ere solutions are invariant by uniqueness, so they converge to $b$ in $d_1$ with convergence of $K$. By continuity of $J$ and $F$ we obtain that
$$
K(b)\geq F(J(b)).
$$

Since $b\in C_v$ and $F$ is nonincreasing,
\[
 K(v)\geq K(b)\geq F(J(b))\geq F(J(v)).
\]
This proves the desired estimate for smooth $v$, which extends to all $v\in\mathcal E^1$ by \cite[Theorem~4.7]{BDL}.
\end{proof}

Next we assume that $(X,\omega)$ is a compact toric manifold with associated polytope $P$, which is not necessarily rationally polarized. We derive a general lower bound for the K-energy when $(X,\omega)$ is K-semistable for all toric test configurations.

\begin{proposition}\label{prop:toric-log-general}
Suppose $\mathcal L_P$ is nonnegative on all continuous convex functions on $P$. Then there is a constant $C>0$ such that
\begin{equation}\label{eq:general-toric-log}
 K(v)\geq-n\log(1+J(v))-C,\qquad v\in\mathcal E^1.
\end{equation}
\end{proposition}

\begin{proof}
Let $v$ be a smooth torus-invariant potential and normalize it by $\sup_X v=0$. Its symplectic potential $u$ then satisfies $u\geq u_0$ by Legendre duality, and by adding the same constant to both we may assume $u_0\geq0$. The mean of $v$ against the reference volume is uniformly bounded under this normalization. Using \eqref{eq:toric-E} in the definition of $J$, we obtain
\begin{equation}\label{eq:toric-u-J}
 \frac1{|P|}\int_Pu\,dx\leq J(v)+C_1.
\end{equation}

In \eqref{eq:toric-M} we already know the sign of $\mathcal L_P(u)$. So it remains to derive an upper bound for the integral of $\log\det D^2u$. The key point is to introduce the weight function
$$w=\prod_j\ell_j^2.$$
Both $w$ and its first derivatives vanish on each facet of $P$. So integration by parts gives
\[
 T_u:=\int_Pw\operatorname{tr}(D^2u)\,dx
 =\int_P(\Delta w)u\,dx\leq C_2(1+J(v)).
\]
Then by the standard estimate $\det D^2u\leq(\operatorname{tr}(D^2u)/n)^n$ and Jensen's inequality, we derive that (cf. \cite[Lemma~18]{SzekelyhidiOptimal})
\begin{align*}
 \int_P\log\det D^2u\,dx
 &\leq n|P|\log\frac{T_u}{n|P|}-n\int_P\log w\,dx\\
 &\leq n|P|\log(1+J(v))+C_3.
\end{align*}
The integral of $\log w$ is finite, so $C_3$ is independent of $u$. Since $\mathcal L_P(u)\geq0$, \eqref{eq:toric-M} gives \eqref{eq:toric-u-J} for all $(S^1)^n$-invariant potentials. Then we conclude by Lemma \ref{lem:compact-projection}.
\end{proof}

The above result also implies that toric K-semistablity (i.e. $\mathcal L_P\geq 0$) is equivalent to K-semistability. In Theorem \ref{thm:equivariant-Kss} we will prove a more general result in this direction.

Finally, we go back to our toric surface. The inequality \eqref{eq:polytope-positive} holds on $NP$, so the above proposition proves \eqref{eq:toric-full-lower}. By Corollary \ref{cor:Kss-geodesic} the surface is K-semistable, so we complete the proof of Theorem \ref{thm:toric-example}.

\section{Equivariant semistability}\label{sec:equivariant}

Suppose that a connected complex reductive group $G$ acts on a smooth polarized manifold $(X,L)$. In the Fano setting one can always take advantage of such symmetry to check K-stability more easily. But it not clear whether such philosophy still holds for general algebraic manifolds. We will show that it still works if one want to test $K$-semistability.

Recall that a test configuration is $G$-equivariant if the $G$-action extends to the total space, commutes with the $\C^*$-action and is compatible with the polarization. We call $(X,L)$ $G$-equivariantly $K$-semistable if every $G$-equivariant test configuration has nonnegative generalized Futaki invariant.

\begin{theorem}\label{thm:equivariant-Kss}
Let a connected complex reductive group $G$ act on a smooth polarized projective manifold $(X,L)$. Then $G$-equivariant $K$-semistability of $(X,L)$ is equivalent to $K$-semistability.
\end{theorem}

Suppose $(X,L)$ admits a destabilizing test configuration. Its ray has negative Mabuchi slope, so Xia's theorem \cite{Xia2021} gives a unique ray of smallest slope among the rays of unit $d_2$-speed from the reference potential. Uniqueness forces this ray to be fixed by a maximal compact subgroup of $G$. We then use Theorem \ref{thm:NA-recovery} to approximate its non-Archimedean metric by $G$-equivariant test configurations and obtain one that destabilizes $(X,L)$.

\subsection{The invariant optimal ray}

Choose a maximal compact subgroup $W\subset G$ and a $W$-invariant form $\omega\in c_1(L)$. For $k\in W$ we have $k^*\omega_u=\omega_{u\circ k}$ and $k^*\Ric(\omega)=\Ric(\omega)$. Pullback by $k$ preserves $\omega^n$ and hence the entropy in \eqref{eq:Chen-Tian}. A change of variables in $E$ and $E_{\Ric(\omega)}$ gives invariance of the remaining terms, so
$$K(u\circ k)=K(u)$$
for every $u\in\mathcal E^1$. The same change of variables preserves the $L^2$ norms of tangent vectors, so pullback is an isometry of $(\mathcal E^2,d_2)$. It fixes $0$ and preserves both the speed and the Mabuchi slope of every ray starting there. We recall the form of Xia's theorem that we need (in a forthcoming paper \cite{Z26-ray}, the second author will give an elementary proof of Xia's result that also applies in $\mathcal E^p$ for every $p\geq 1$).

\begin{theorem}[\cite{Xia2021}]\label{thm:Xia-ray}
Assume there is a geodesic ray in $\mathcal E^2$ from $0$ with negative Mabuchi slope. Among the rays of unit $d_2$-speed from $0$, a unique ray $u_*$ minimizes the Mabuchi slope. Its slope is strictly negative.
\end{theorem}

\begin{corollary}\label{lem:optimal-invariant}
The minimizing ray $u_*$ is $W$-invariant. Its associated non-Archimedean metric is $G$-invariant, with $ K^{\NA}(u_*)\leq K\{u_{*,t}\}<0. $
\end{corollary}

\begin{proof}
For $k\in W$, the ray $k\cdot u_*$ also starts at $0$, has unit speed and attains the minimal slope. Uniqueness in Theorem \ref{thm:Xia-ray} gives $k\cdot u_*=u_*$. The ray has finite Mabuchi slope, so Li's theorem recalled in \eqref{eq:Li-slope-inequality} gives maximality and $K^{\NA}(u_*)\leq K\{u_{*,t}\}$.

That the associated non-Archimedean metric is $G$-invariant is explained in, e.g., \cite[Remark 10.2]{DarvasZhang2025}.
\end{proof}

\begin{proof}[Proof of Theorem \ref{thm:equivariant-Kss}]
If $(X,L)$ is not $K$-semistable, there is a test configuration with negative Futaki invariant. Its geodesic ray is linearly bounded, so in $\mathcal E^2$, and has negative K-energy slope by \eqref{eq:NA-Fut-correction}. Theorem \ref{thm:Xia-ray} and Corollary \ref{lem:optimal-invariant} therefore give a ray $u_*$ with $K^{NA}(u_*)\leq K\{u_{*,t}\}<0.$ The equivariant assertion of Theorem \ref{thm:NA-recovery} gives a $G$-equivariant test configurations for which $ K^{\NA}(\mathcal X,\mathcal L)<0. $ Hence, in view of \eqref{eq:NA-Fut-correction}, $(X,L)$ is not $G$-equivariantly $K$-semistable.
\end{proof}

\subsection{More general groups}

For log Fano pairs, Zhuang's semistability theorem applies to an arbitrary algebraic group of automorphisms \cite[Theorem~1.1]{Zhuang2021}. Our proof for a general polarization uses reductivity at two points. It allows us to pass from invariance under a maximal compact subgroup to algebraic $G$-invariance, and it is a hypothesis of the equivariant approximation theorem. This suggests the following question.

\begin{question}
Let $G$ be an arbitrary algebraic group of polarized automorphisms of a smooth polarized projective manifold $(X,L)$. Is $G$-equivariant $K$-semistability equivalent to $K$-semistability?
\end{question}

For K-polystability there is a further difficulty. Xia's uniqueness theorem applies when the minimum slope is strictly negative. When the minimum is zero there can be several rays of zero slope, so the above argument fails to pick out an invariant ray. This leads us to the following.

\begin{question}
Let $G$ be a reductive group acting on $(X,L)$. Is $G$-equivariant $K$-polystability equivalent to $K$-polystability?
\end{question}

Note that the above conjectured equivalence indeed holds when it comes 'uniform' stability notions, as they are all equivalent to the existence of cscK metrics, thanks to \cite{Trusiani2026}. But it seems that a purely algebraic proof is still missing.

\section{Further questions}\label{subsec:questions}

Finally we propose a few more questions for future research. The first concerns the definition of K-polystability for a general polarization. In the deformation of Liu's fivefold the Futaki invariant is positive at every rational parameter, yet vanishes at the irrational parameter corresponding to some cusp cscK metrics. This suggests that one should probably allow the polarization of a test configuration to be irrational.

\begin{question}\label{q:real-YTD}
Let $(X,L)$ be a smooth polarized projective manifold. Suppose it is K-polystable for all normal test configurations polarized by relatively semiample real divisor classes. Does $c_1(L)$ contain a cscK metric?
\end{question}

Here K-polystability means that the generalized Futaki invariant is nonnegative and that equality occurs only for product configurations. The uniform Yau--Tian--Donaldson correspondence on the completed non-Archimedean space \cite{BoucksomJonsson2025,DarvasZhang2025, Trusiani2026} involves a quantitative lower bound on a larger space of metrics. What we ask here is whether allowing real polarizations on test configurations suffices to detect the zero-slope obstruction to the existence of a cscK metric.

Regarding the lower bound of K-energy, we ask the following.
\begin{question}\label{q:log-general}
Given a smooth $K$-semistable polarized manifold, are there constants $C_1,C_2$ for which
\[
 K(u)\geq-C_1\log(1+J(u))-C_2,\qquad u\in\mathcal E^1?
\]
If possible, determine the sharp coefficient $C_1$.
\end{question}

In the toric case, with $\mathcal L_P\geq 0$ on convex functions, Proposition \ref{prop:toric-log-general} gives $C_1=n$, but it is not clear if this is optimal. One can also ask when $K$ has a lower bound. Liu's fivefold has such a bound, but the toric surface does not. So it would be interesting to distinguish these two behaviours by a geometric condition on $(X,L)$.

The next question should be compared with the K-moduli of Fano varieties.

\begin{question}\label{q:cusp-limits}
Under what hypotheses does a $K$-semistable polarized manifold admit a sequence of almost cscK metrics whose Gromov--Hausdorff limits form a finite collection of complete finite-volume cscK manifolds? In what sense is the degeneration unique and how to describe its moduli? Whether collapsing can occur along an almost cscK sequence or other canonical paths (such as the Calabi flow)?
\end{question}

\appendix

\section{Numerical data for the toric surface}\label{app:toric-code}

\subsection{The parameters and the cap inequality}\label{app:cap-proof}

We give the exact data for the polytope in Section \ref{sec:toric} and verify the inequality for its caps. The five parameters $a,r,d,b_1,b_2$ are rational. Their common denominator $N$ and their numerators are
\begin{equation}\label{eq:toric-parameters}
\begin{aligned}
N&=233424199794014585626440859218355898199616471361,\\
Na&=37518361175681406688420048857801275772893374716,\\
Nr&=74253035462613832698134441949858597189986989911,\\
Nd&=35138526423155972834544677425018124042308308,\\
Nb_1&=82215449307921133378068883217054712416213353,\\
Nb_2&=9790924732543726765831782913745957995833292.
\end{aligned}
\end{equation}

Put $\eta=r-a$ and $\tau=1+\frac{13}{3}a+\frac23d-\frac{16}{3}r$. In the coordinates of the untranslated right cap $Q$, the vertices on the upper half of the outer boundary are as follows, starting at the tip and moving towards the base $x=0$.
\begin{center}
\begin{tabular}{c|cc}
$j$ & $x_j$ & $y_j$\\ \hline
1&$r$&$\tau$\\
2&$r-d$&$\tau+6d$\\
3&$r-3d$&$\tau+17d$\\
4&$a+5d$&$1-a-25d$\\
5&$a+b_1$&$1-a-5b_1$\\
6&$a+b_2$&$1-a-b_1-4b_2$\\
7&$a-b_2$&$1-a-b_1+2b_2$\\
8&$a-b_1$&$1-a+b_1$\\
9&$0$&$1$
\end{tabular}
\end{center}
The convex hull of these points and their reflections in the $x$-axis is $Q$. Translate by $(1,0)$ to obtain the right cap of $P$, and reflect the result in the $y$-axis to obtain the left cap. In particular, $R$ is even, equals $r$ on $[0,\tau]$ and is affine between successive vertices in the table. Each edge of the cap has positive length, and for the whole polytope we find
\[
 |P|=\int_{\partial P}d\sigma=8-20\eta+20d.
\]
Integrating the linear pieces of $R$ gives the two identities in \eqref{eq:cap-moments}. The program in Section \ref{app:toric-program} also checks directly, with rational arithmetic, that the boundary and area measures of the cap have the same mass and first moments.

To check the sign of $\mathcal L_Q$ on hinges, consider a line crossing the interior of $Q$. Once the two boundary edges it meets are fixed, only the positions of the two endpoints along those edges vary. Number the eighteen vertices counterclockwise by writing
\[
 (q_0,\ldots,q_{17})=
 \bigl((x_9,-y_9),\ldots,(x_1,-y_1),(x_1,y_1),\ldots,(x_9,y_9)\bigr).
\]
Taking indices modulo eighteen, we denote the boundary mass of $[q_i,q_{i+1}]$ by $W_i$. In the order above we have
\[
 (W_0,\ldots,W_{17})=(U_8,\ldots,U_1,2\tau,U_1,\ldots,U_8,0),
\]
where
\[
 (U_1,\ldots,U_8)=
 \left(d,d,\frac{\eta-8d}{3},5d-b_1,b_1-b_2,2b_2,b_1-b_2,a-b_1\right).
\]
For $i<j<i+18$, choose points on the two edges using parameters $s,t\in[0,1]$. We write $p,q$ for these endpoints and fix the sign and scale of the defining affine function $\ell$ by setting
\[
 p=q_i+s(q_{i+1}-q_i),\qquad
 q=q_j+t(q_{j+1}-q_j),\qquad
 \ell(z)=\det(p-q,z-q).
\]
With this orientation $\ell$ is nonnegative along the counterclockwise arc from $p$ to $q$. On each edge of that arc the mean of $\ell$ is the average of its two endpoint values. Accounting for the fractions $1-s$ and $t$ of the first and last edges gives the boundary integral
\begin{align}\label{eq:hinge-boundary}
 B_{ij}(s,t)={}&\frac{(1-s)W_i\ell(q_{i+1})+tW_j\ell(q_j)}2\nonumber\\
 &+\frac12\sum_{k=i+1}^{j-1}W_k\bigl(\ell(q_k)+\ell(q_{k+1})\bigr).
\end{align}
For the area integral, list the vertices of the region cut off by the chord as $(v_0,\ldots,v_m)=(p,q_{i+1},\ldots,q_j,q)$. Joining $p$ to the other vertices divides this region into triangles. On each triangle the integral of $\ell$ is its area times the mean of the three vertex values. Since $\ell(p)=0$, the sum is
\begin{equation}\label{eq:hinge-interior}
 I_{ij}(s,t)=\frac16\sum_{k=1}^{m-1}
 \det(v_k-p,v_{k+1}-p)\bigl(\ell(v_k)+\ell(v_{k+1})\bigr).
\end{equation}
It follows that $\mathcal L_Q(\ell_+)=H_{ij}=B_{ij}-I_{ij}$. This polynomial has degree at most two in each of $s$ and $t$. Indeed, both the triangle determinants in \eqref{eq:hinge-interior} and the values of $\ell$ at fixed cap vertices are affine in each parameter separately. The products in \eqref{eq:hinge-boundary} have the same degree bound.

We may choose the boundary arc with fewer edges. Reversing orientation replaces $\ell$ by $-\ell$, and the two hinges differ by the affine function $\ell_+-(-\ell)_+=\ell$. Their values under $\mathcal L_Q$ agree by \eqref{eq:cap-affine}. For $0\leq i<j\leq17$ we therefore work with
\[
 \widehat H_{ij}(s,t)=
 \begin{cases}
 H_{ij}(s,t),& j-i\leq9,\\
 H_{j,i+18}(t,s),&j-i>9.
 \end{cases}
\]
To check the sign on the whole unit square, write this polynomial in the Bernstein basis. Take the nodes $(z_0,z_1,z_2)=(0,1/2,1)$ and the matrix
\[
 T=\begin{pmatrix}1&0&0\\-1/2&2&-1/2\\0&0&1\end{pmatrix}.
\]
Multiplication by $T$ takes the three nodal values of a quadratic to its Bernstein coefficients. Applying this in each variable gives
\begin{equation}\label{eq:bernstein-coefficients}
 \beta^{ij}_{uv}=\sum_{k,l=0}^2T_{uk}\widehat H_{ij}(z_k,z_l)T_{vl},
 \qquad0\leq u,v\leq2.
\end{equation}
The corresponding expansion is
\[
 \widehat H_{ij}(s,t)=\sum_{u,v=0}^2\beta^{ij}_{uv}
 \binom2u s^u(1-s)^{2-u}\binom2v t^v(1-t)^{2-v}.
\]
All the basis functions are nonnegative on $[0,1]^2$. Thus if the nine coefficients for a pair are nonnegative, the desired inequality holds for every chord meeting those two edges.

\begin{lemma}\label{lem:cap-certificate}
For each of the $152$ pairs of edges other than $(0,16)$, all nine coefficients in \eqref{eq:bernstein-coefficients} are nonnegative. Of the $1368$ coefficients so obtained, $1241$ are positive and $127$ are zero. Every positive coefficient exceeds $3/10^{13}$.
\end{lemma}

\begin{proof}
For each pair, the program in Section \ref{app:toric-program} evaluates \eqref{eq:hinge-boundary} and \eqref{eq:hinge-interior} at the nine pairs of interpolation nodes and applies \eqref{eq:bernstein-coefficients}. The input consists of the integers in \eqref{eq:toric-parameters}. The calculation uses exact fractions to count the positive and zero coefficients and to compare the smallest positive one with $3/10^{13}$.
\end{proof}

There remains the pair $(0,16)$. These are the two edges adjoining the base, which has boundary weight zero. Set $h=a-b_1<1$ and parametrize the endpoints on these edges by
\[
 p=(\alpha,-1+\alpha),\qquad q=(\beta,1-\beta),
 \qquad0\leq\alpha,\beta\leq h.
\]
Orient the chord so that $\ell$ is positive on the side facing the base. The boundary integral then comes from the two edge segments between the base and the endpoints of the chord. Subtracting the integral over the region bounded by those segments, the base and the chord gives
\begin{equation}\label{eq:exceptional-hinge}
 \mathcal L_Q(\ell_+)=
 \frac{(\alpha-\beta)^2+\alpha\beta(\alpha+\beta-2\alpha\beta)}3\geq0.
\end{equation}
The sign follows from $\alpha+\beta-2\alpha\beta=\alpha(1-\beta)+\beta(1-\alpha)\geq0$. The program checks the formula at the nine interpolation nodes. Both sides have degree at most two in each parameter, so their values at these nodes determine them on the whole square.

Up to orientation and a positive rescaling of $\ell$, this covers every line crossing the interior of $Q$. Chords through a vertex follow by continuity. If the line misses the interior, the hinge is affine on $Q$ (possibly identically zero), and its functional vanishes. This proves the hinge inequality used in \eqref{eq:cap-convex-positive}.

\subsection{The polarization in the blowup basis}\label{app:blowup-data}

In the blowup description of Section \ref{app:blowup}, we use the total transforms of the exceptional divisors as basis classes. Write $E_1,\ldots,E_5$ for the first five. In the quadrant with signs $\varepsilon$, let $F_{\varepsilon,k}$ denote the class for the ray $(k\varepsilon_1,\varepsilon_2)$, $2\leq k\leq6$. The classes for the last two rays in that quadrant are $G_\varepsilon$ and $Z_\varepsilon$, in order of insertion.

Let $H$ be the pullback of the class of a line in $\Pj^2$. We use the parameters $a,r,d,b_1,b_2$ and their common denominator $N$ from \eqref{eq:toric-parameters}. Recall that
\[
 \eta=r-a,\qquad \tau=1+\frac{13}{3}a+\frac23d-\frac{16}{3}r,
\]
and denote the multiplicities of the exceptional divisors in each quadrant by
\begin{align*}
 \mu_2&=\eta+b_1, & \mu_3&=\eta+b_2,\\
 \mu_4&=\eta-b_2, & \mu_5&=\eta-b_1,\\
 \mu_6&=\frac{\eta-2d}{3}, &
 \mu_G&=\frac{\eta-5d}{3},\qquad
 \mu_Z=\frac{\eta-8d}{3}.
\end{align*}
In this basis the class of the polarization is
\begin{align}\label{eq:toric-line-bundle}
 [L]=N\Bigl[&(4+r)H-(2-r)E_1-(2+r)E_2-r(E_3+E_4+E_5)\nonumber\\
 &-\sum_{\varepsilon\in\{\pm1\}^2}
 \left(\sum_{k=2}^6\mu_kF_{\varepsilon,k}
       +\mu_GG_\varepsilon+\mu_ZZ_\varepsilon\right)\Bigr].
\end{align}
Multiplying by $N$ clears all denominators for the values in \eqref{eq:toric-parameters}. These values also satisfy
\begin{equation}\label{eq:toric-parameter-order}
 0<b_2<b_1<5d<a,\qquad \eta>8d,\qquad \tau>0,\qquad r<1.
\end{equation}

To check ampleness, let $D_\nu$ be the invariant curve corresponding to the primitive generator $\nu$. At each blowup centred on this curve, the degree of the polarization on its strict transform drops by the new exceptional multiplicity. For example, the curve inserted at $(5\varepsilon_1,\varepsilon_2)$ starts with degree $N\mu_5$. Three later centres lie on its successive strict transforms, so its final degree divided by $N$ is $\mu_5-\mu_6-\mu_G-\mu_Z=5d-b_1$. The same computation gives the degrees in the table. By reflection it suffices to list the rays in the closed first quadrant.
\[
\begin{array}{c@{\quad}c@{\qquad\qquad}c@{\quad}c}
 \nu & (L\cdot D_\nu)/N & \nu & (L\cdot D_\nu)/N\\ \hline
 (1,0)  & 2\tau          & (4,1) & b_1-b_2\\
 (6,1)  & d              & (3,1) & 2b_2\\
 (11,2) & d              & (2,1) & b_1-b_2\\
 (16,3) & (\eta-8d)/3   & (1,1) & a-b_1\\
 (5,1)  & 5d-b_1        & (0,1) & 2
\end{array}
\]
All entries are positive by \eqref{eq:toric-parameter-order}, proving that $L$ is ample. The program checks the degrees individually on all thirty-six invariant curves.

To identify the polarization defined by the polytope, first note that the vertices of $P$ lie in $N^{-1}\mathbb Z^2$. Since $\gcd(N,Nr)=1$, this denominator is minimal. The normal fan of $NP$ is the fan of Section \ref{app:blowup}. Before dilation, the support function $h(\nu)=\max_{z\in P}\langle\nu,z\rangle$ gives $h(u)+h(v)+h(w)=4+r$ on the original fan of $\Pj^2$. This is the coefficient of $H$. On inserting the ray $\nu+\nu'$ between two adjacent rays, we subtract $h(\nu)+h(\nu')-h(\nu+\nu')$ times the new exceptional divisor from the pullback. Following the blowups in order and multiplying by $N$ gives exactly \eqref{eq:toric-line-bundle}.

\subsection{The verification program}\label{app:toric-program}

The program \texttt{verify\_toric.py}, reproduced below, checks the Delzant condition, the mass and moment identities, the Bernstein coefficients, the exceptional hinge formula and the intersection numbers on the blowup. To run it, use \texttt{python3 verify\_toric.py} with Python~3.9 or later. The calculations use rational arithmetic throughout. Only the area and the coefficient of logarithmic decrease are printed as decimals in the final summary.

\begin{lstlisting}[language=Python,basicstyle=\ttfamily\scriptsize,
 breaklines=true,columns=fullflexible,keepspaces=true,
 showstringspaces=false,numbers=left,numberstyle=\tiny,
 numbersep=5pt,frame=single,rulecolor=\color{black!20},
 xleftmargin=1.5em,framexleftmargin=.5em,tabsize=4]
#!/usr/bin/env python3
"""Exact certificate for the rational 36-edge example; Python >= 3.9.
No packages or external input are required. All tests use rational arithmetic.
Run: python3 verify_toric.py [output.json]
"""
from fractions import Fraction as F
from math import gcd, lcm
import json
import sys

N = 233424199794014585626440859218355898199616471361
nums = (
    37518361175681406688420048857801275772893374716,
    74253035462613832698134441949858597189986989911,
    35138526423155972834544677425018124042308308,
    82215449307921133378068883217054712416213353,
    9790924732543726765831782913745957995833292,
)
a, r, d, b1, b2 = (F(k, N) for k in nums)
eta = r-a
tip = 1 + F(13, 3)*a + F(2, 3)*d - F(16, 3)*r

def check(b, message):
    if not b:
        raise AssertionError(message)

def sub(v, w):
    return (v[0]-w[0], v[1]-w[1])

def det(v, w):
    return v[0]*w[1]-v[1]*w[0]

def dot(v, w):
    return v[0]*w[0]+v[1]*w[1]

def lerp(v, w, s):
    return (v[0]+s*(w[0]-v[0]), v[1]+s*(w[1]-v[1]))

def normal(v, w):
    dx, dy = sub(w, v)
    scale = lcm(dx.denominator, dy.denominator)
    ix, iy = int(scale*dx), int(scale*dy)
    g = gcd(abs(ix), abs(iy))
    check(g > 0, 'zero edge')
    return (iy//g, -ix//g)

def mass(v, w):
    p, q = normal(v, w)
    dx, dy = sub(w, v)
    return dy/p if p else -dx/q

def moments(vs):
    values = [F(0), F(0), F(0)]
    for v, w in zip(vs, vs[1:]+vs[:1]):
        c = det(v, w)
        values[0] += c/2
        values[1] += (v[0]+w[0])*c/6
        values[2] += (v[1]+w[1])*c/6
    return tuple(values)

def boundary(vs, ws):
    out = [F(0), F(0), F(0)]
    for v, w, weight in zip(vs, vs[1:]+vs[:1], ws):
        out[0] += weight
        out[1] += weight*(v[0]+w[0])/2
        out[2] += weight*(v[1]+w[1])/2
    return tuple(out)

check(0 < b2 < b1 < 5*d < a, 'offset order')
check(eta > 8*d and tip > 0 and r < 1, 'tip order')
check(a-b1 < 1, 'exceptional-pair range')
upper = [(r,tip), (r-d,tip+6*d), (r-3*d,tip+17*d),
         (a+5*d,1-a-25*d), (a+b1,1-a-5*b1),
         (a+b2,1-a-b1-4*b2), (a-b2,1-a-b1+2*b2),
         (a-b1,1-a+b1), (F(0),F(1))]
cap = [(x,-y) for x,y in reversed(upper)] + upper
weights = [d,d,(eta-8*d)/3,5*d-b1,b1-b2,2*b2,b1-b2,a-b1]
weights = list(reversed(weights))+[2*tip]+weights+[F(0)]
check(all(x > 0 for x in weights[:-1]), 'positive cap weights')
check(all(mass(cap[i],cap[i+1]) == weights[i] for i in range(17)),
      'canonical cap weights')
check(moments(cap) == boundary(cap, weights), 'affine cap moments')

# H_ij is the functional on the hinge positive on the i-to-j arc.
def hinge(i, j, s, t):
    n = len(cap)
    p = lerp(cap[i % n], cap[(i+1) % n], s)
    q = lerp(cap[j % n], cap[(j+1) % n], t)
    def ell(z):
        return det(sub(p,q),sub(z,q))
    bd = ((1-s)*weights[i % n]*ell(cap[(i+1) % n])
          +t*weights[j % n]*ell(cap[j % n]))/2
    for k in range(i+1,j):
        bd += weights[k % n]*(ell(cap[k % n])+ell(cap[(k+1) % n]))/2
    arc = [p]+[cap[k % n] for k in range(i+1,j+1)]+[q]
    interior = F(0)
    for v,w in zip(arc[1:-1],arc[2:]):
        interior += det(sub(v,p),sub(w,p))*(ell(v)+ell(w))/6
    return bd-interior

def short_hinge(i,j,s,t):
    if j-i <= len(cap)//2:
        return hinge(i,j,s,t)
    return hinge(j,i+len(cap),t,s)

nodes = (F(0),F(1,2),F(1))
T = ((F(1),F(0),F(0)),(F(-1,2),F(2),F(-1,2)),
     (F(0),F(0),F(1)))
positive = zero = 0
minimum = None
for i in range(18):
    for j in range(i+1,18):
        if (i,j) == (0,16):
            continue
        values = [[short_hinge(i,j,s,t) for t in nodes] for s in nodes]
        for u in range(3):
            for v in range(3):
                c = sum(T[u][k]*values[k][l]*T[v][l]
                        for k in range(3) for l in range(3))
                check(c >= 0, 'negative Bernstein coefficient')
                if c:
                    positive += 1
                    minimum = c if minimum is None else min(c,minimum)
                else:
                    zero += 1
check((positive,zero) == (1241,127), 'certificate counts')
check(minimum > F(3,10**13), 'positive coefficient bound')

# Nine exact values identify a polynomial of bidegree at most (2,2).
h = a-b1
for s in nodes:
    for t in nodes:
        alpha, beta = s*h,(1-t)*h
        value = ((alpha-beta)**2
                 +alpha*beta*(alpha+beta-2*alpha*beta))/3
        check(short_hinge(0,16,s,t) == value, 'exceptional identity')

right = [(1+x,y) for x,y in upper]
top = right+[(-x,y) for x,y in reversed(right)]
vertices = top+[(-x,-y) for x,y in top]
edges = list(zip(vertices,vertices[1:]+vertices[:1]))
normals = [normal(v,w) for v,w in edges]
masses = [mass(v,w) for v,w in edges]
check(len(vertices) == len(set(vertices)) == 36, '36 vertices')
check(all(det(v,w) == 1 for v,w in
          zip(normals,normals[1:]+normals[:1])), 'Delzant fan')
for i,nu in enumerate(normals):
    height = dot(nu,vertices[i])
    check(dot(nu,vertices[(i+1)%36]) == height, 'support equality')
    check(all(dot(nu,v) < height for k,v in enumerate(vertices)
              if k not in (i,(i+1)%36)), 'strict supports')
check(lcm(*(x.denominator for v in vertices for x in v)) == N,
      'denominator')
area, mx, my = moments(vertices)
check((area,mx,my) == boundary(vertices,masses), 'global affine moments')
check(area == 8-20*eta+20*d and mx == my == 0, 'area')

# Follow all point blowups and the total-exceptional Picard basis.
def support(nu):
    return max(dot(nu,v) for v in vertices)
fan = [(1,0),(0,1),(-1,-1)]
curves = {v:[1]+[0]*33 for v in fan}
multiplicities = []
def blowup(v,w,mu):
    for vv,ww in ((v,w),(w,v)):
        for k in range(len(fan)):
            if fan[k] == vv and fan[(k+1)%len(fan)] == ww:
                v,w = vv,ww
                break
        else:
            continue
        break
    else:
        raise AssertionError('nonadjacent blowup')
    check(det(v,w) == 1, 'smooth blowup')
    nu = (v[0]+w[0],v[1]+w[1])
    check(mu == support(v)+support(w)-support(nu) and mu > 0,
          'exceptional coefficient')
    check((N*mu).denominator == 1, 'integral coefficient')
    index = len(multiplicities)+1
    curves[v][index] -= 1
    curves[w][index] -= 1
    curves[nu] = [0]*34
    curves[nu][index] = 1
    fan.insert(k+1,nu)
    multiplicities.append(mu)
    return nu
u,v,w = fan.copy()
blowup(v,w,2-r)
blowup(w,u,2+r)
blowup(u,v,r)
blowup((-1,0),(0,1),r)
blowup((1,0),(0,-1),r)
mu = {2:eta+b1,3:eta+b2,4:eta-b2,5:eta-b1,6:(eta-2*d)/3}
for e1,e2 in ((1,1),(-1,1),(-1,-1),(1,-1)):
    for k in range(2,7):
        blowup((e1,0),((k-1)*e1,e2),mu[k])
    g = blowup((6*e1,e2),(5*e1,e2),(eta-5*d)/3)
    blowup(g,(5*e1,e2),(eta-8*d)/3)
check(len(multiplicities) == 33 and set(fan) == set(normals), 'fan')
check((4+r)**2-sum(x*x for x in multiplicities) == 2*area, 'L square')
check(3*(4+r)-sum(multiplicities) == area, 'anticanonical degree')
for nu,c in curves.items():
    degree = (4+r)*c[0]+sum(x*y for x,y in zip(multiplicities,c[1:]))
    check(degree == dict(zip(normals,masses))[nu] and degree > 0,
          'invariant curve degree')
report = {'passed':True,'edges':36,'blowups':33,
          'N':str(N),'area':str(area),'coefficient':str(2/area),
          'positive':positive,'zero':zero,
          'minimum_positive':str(minimum),
          'vertices':[[str(x),str(y)] for x,y in vertices]}
print('ALL EXACT CHECKS PASSED')
print('152 pairs: 1241 positive and 127 zero Bernstein coefficients.')
print('33 smooth point blowups; all 36 curve degrees positive.')
print('Diagnostics only: area =',float(area),' coefficient =',float(2/area))
if len(sys.argv) > 1:
    with open(sys.argv[1],'w',encoding='utf-8') as stream:
        json.dump(report,stream,indent=2)
\end{lstlisting}

\begingroup
\raggedright
\bibliographystyle{alpha}
\bibliography{ref}
\endgroup

\small
\noindent {\sc Beijing International Center for Mathematical Research, Peking University}\\
{\tt gtian@math.pku.edu.cn}\vspace{0.1in}

\noindent {\sc School of Mathematical Sciences, Beijing Normal University}\\
{\tt kwzhang@bnu.edu.cn}

\end{document}